\documentclass[a4paper,12pt]{amsart}

\usepackage{amsmath,amssymb,paralist,upgreek,xcolor}
\usepackage[colorlinks=true,linkcolor=magenta,citecolor=cyan,urlcolor=olive]{hyperref}
\usepackage{cleveref}
\usepackage[top=2cm,bottom=2cm,left=3cm,right=3cm]{geometry}

\numberwithin{equation}{section}
\newtheorem{theorem}{Theorem}[section]
\newtheorem{lemma}[theorem]{Lemma}
\newtheorem{corollary}[theorem]{Corollary}
\newtheorem{proposition}[theorem]{Proposition}
\theoremstyle{definition}

\newcommand{\avg}[2]{\langle #1\rangle_{#2}}
\newcommand{\R}{\mathbb R}
\newcommand{\e}{\mathrm e}
\newcommand{\dd}{\mathrm d}

\title[Weighted estimates for Schr\"odinger operators]{Riesz transforms, maximal operators\\and weights for Schr\"odinger operators\\with certain potentials}
\author{Yunxiang Wang, Lixin Yan and Yufeng Yang}
\address{Yunxiang Wang, Department of Mathematics, Sun Yat-sen University, Guangzhou, 510275, P. R. China}
\email{\href{mailto:wangyx677@mail.sysu.edu.cn}{wangyx677@mail.sysu.edu.cn}}
\address{Lixin Yan, Department of Mathematics, Sun Yat-sen University, Guangzhou, 510275, P. R. China}
\email{\href{mailto:mcsylx@mail.sysu.edu.cn}{mcsylx@mail.sysu.edu.cn}}
\address{Yufeng Yang, Department of Mathematics, Sun Yat-sen University, Guangzhou, 510275, P. R. China}
\email{\href{mailto:yangyf57@mail2.sysu.edu.cn}{yangyf57@mail2.sysu.edu.cn}}
\date{\today}
\hypersetup{pdftitle={Weighted estimates for the Riesz transform and the heat maximal operator of a Schrodinger operator}}
\begin{document}

\begin{abstract}
Let $L=-\Delta+V$ on $\R^n$, $n\ge1$, and $1<p<\infty$. For $V=|F|^\alpha$, where $F$ is a nonzero real polynomial and $\alpha>0$, we characterize the weights $w$ for which $\nabla L^{-1/2}$ is bounded on $L^p(w)$. The same weights give boundedness of the heat maximal operator. Our criterion consists of a local $A_p$ condition and a comparison of the averages of $w$ on two critical balls. The factor in this comparison is determined by the supremum of $(4\uppi t)^{n/2}p_t(x,y)$ over $t>0$, where $p_t$ is the heat kernel of $L$. For $V\in RH_q$ with $q>1$ and $q\ge n$, the same criterion characterizes boundedness of the Riesz transform. For $q>1$ and $q\ge n/2$ we give separate characterizations for the two operators.
\end{abstract}
\maketitle

\section{Introduction}
In this paper we consider the Schr\"odinger operator
\begin{align}\label{e1.0}
L=-\Delta+V(x)
\end{align}
on $\R^n$, $n\ge1$, where $V$ is nonnegative and locally integrable. Let $H_t=\e^{-tL}$ and denote its Schwartz kernel by $p_t(x,y)$. The Riesz transform of $L$ is given by
\begin{align}\label{e1.1}
Rf:=\nabla L^{-\frac12}f=\frac1{\sqrt\uppi}\int_0^\infty\nabla\e^{-sL}f\,\frac{\dd s}{\sqrt s}.
\end{align}
We take the integral in \eqref{e1.1} as a limit in $L^2$ with both ends truncated. The spectral theorem and $\|\nabla u\|_2\le\|L^{1/2}u\|_2$ give $R=\nabla L^{-1/2}$ and $\|R\|_{2\to2}\le1$. The heat maximal operator is
\begin{align}\label{e1.2}
H^*f(x):=\sup_{t>0}H_t|f|(x).
\end{align}

Let $1<p<\infty$ and let $w$ be locally integrable with $0<w<\infty$ almost everywhere. We write
\begin{align*}
p':=\frac p{p-1},\qquad\sigma:=w^{1-p'},\qquad w(E):=\int_Ew,\qquad\avg fE:=\frac1{|E|}\int_Ef.
\end{align*}
We are interested in the two estimates
\begin{gather}
\|Rf\|_{L^p(w)}\lesssim\|f\|_{L^p(w)},\label{eq:R}\\
\|H^*f\|_{L^p(w)}\lesssim\|f\|_{L^p(w)}.\label{eq:H}
\end{gather}
Here $L^p(w):=L^p(\R^n,w(x)\,\dd x)$, $|Rf(x)|$ is the Euclidean norm of $Rf(x)$, and $f$ may first be taken bounded and compactly supported.

For $V=0$ each estimate holds if and only if
\begin{align*}
[w]_{A_p}=\sup_B\avg wB\avg\sigma B^{p-1}<\infty,
\end{align*}
where $B$ runs over all Euclidean balls. Indeed, $\sup_{t>0}\e^{t\Delta}|f|\asymp Mf$, where $Mf(x)=\sup_{r>0}\avg{|f|}{B(x,r)}$. For the classical Riesz transform one obtains necessity by testing its first component on two translates of a ball. See Muckenhoupt \cite{Muck} and Coifman and Fefferman \cite{CF} for the weighted estimates. See also Stein \cite{Stein} for the classical theory.

For a nonzero potential the two estimates may hold for weights of exponential growth. Bailey \cite[Theorem~1.1 and Conjecture~1.1]{Bailey} gave sufficient conditions for Riesz transforms and asked for upper and lower bounds on the two weight classes in terms of balls in the Agmon distance. For related sufficient conditions with exponential weights see Dalmasso, Lezama and Toschi \cite[Theorem~5.4]{DLT}. For the harmonic oscillator, Bailey obtained weighted estimates for $H^*$ in \cite{BaileyMax} and \cite[Section~7.4]{Bailey}, while a complete characterization of the common weight class for $R$ and $H^*$ was given in \cite{WYZ}.

Unless otherwise stated, we assume that
\begin{align}\tag{RH}\label{eq:RH}
0\not\equiv V\in RH_q\qquad\text{for some }1<q<\infty\text{ with }q\ge\frac n2.
\end{align}
Here $V\in RH_q$ means that
\begin{align*}
\avg{V^q}B^{\frac1q}\lesssim\avg VB
\end{align*}
for every ball $B$. In dimensions one and two we only require $q>1$. For unweighted estimates for the Riesz transform in all dimensions see Auscher and Ben Ali \cite[Theorem~1.2(3)]{AB07}.

Put
\begin{align*}
\rho(x)=\sup\left\{r>0:r^{2-n}\int_{B(x,r)}V\le1\right\}.
\end{align*}
Write $B_x=B(x,\rho(x))$ and 
\begin{align}\label{eq:w}
W(x)=\avg w{B_x}.
\end{align}
For $x\ne y$ let
\begin{align}\label{eq:heatsup}
\mathcal H_V(x,y)=\sup_{t>0}(4\uppi t)^{\frac n2}p_t(x,y).
\end{align}
By positivity and the free heat kernel bound, $0<\mathcal H_V(x,y)\le1$. For a constant potential $V=\mu^2$ with $\mu>0$, $\mathcal H_V(x,y)=\e^{-\mu|x-y|}$.

We shall use the following two conditions.
\begin{align}\tag{A}\label{eq:A}
\sup_{x\in\R^n,\;0<r\le\rho(x)}\avg w{B(x,r)}\avg\sigma{B(x,r)}^{p-1}<\infty.
\end{align}
\begin{align}\tag{G}\label{eq:G}
\sup_{x\ne y}\left[\sup_{t>0}(4\uppi t)^{\frac n2}p_t(x,y)\right]^\theta\left(\frac{W(x)}{W(y)}\right)^{\frac1p}<\infty\quad\text{for some }0<\theta<1,
\end{align}
where $W(x)$ is defined in \eqref{eq:w}.

\begin{theorem}\label{thm:main}
Let $n\ge1$ and $1<p<\infty$. Assume \eqref{eq:RH}.
\begin{asparaenum}[\rm (i)]
\item If $V=|F|^\alpha$ for a nonzero real polynomial $F$ and $\alpha>0$, then \eqref{eq:R} and \eqref{eq:H} are equivalent. Each holds if and only if \eqref{eq:A} and \eqref{eq:G} hold.
\item If $q\ge n$, then \eqref{eq:R} holds if and only if \eqref{eq:A} and \eqref{eq:G} hold.
\item Conditions \eqref{eq:A} and \eqref{eq:G} imply \eqref{eq:H}. Conversely, \eqref{eq:H} implies \eqref{eq:A} and, for every $\varepsilon>0$,
\begin{align}\label{eq:nonsharp}
\sup_{x\ne y}\mathcal H_V(x,y)^{1+\varepsilon}\left(\frac{W(x)}{W(y)}\right)^{\frac1p}<\infty.
\end{align}
Furthermore, \eqref{eq:H} is equivalent to \eqref{eq:A} and \eqref{eq:G} if either of the following holds. The first is that there exists $A\ge1$ such that for every $l\ge1$ one can find $R_l<\infty$ with
\begin{align}\tag{C}\label{eq:flat}
A^{-1}\le\frac{\rho(y)}{\rho(x)}\le A\qquad(|x|\ge R_l,\quad|y-x|\le l\rho(x)).
\end{align}
The second is that for some $A\ge1$, some nonzero real polynomial $F$ and some $\alpha>0$,
\begin{align}\tag{P}\label{eq:polynomial}
A^{-1}\rho_{|F|^\alpha}(x)\le\rho(x)\le A\rho_{|F|^\alpha}(x),\qquad x\in\R^n.
\end{align}
Here $\rho_{|F|^\alpha}$ is the critical radius of $|F|^\alpha$.
\end{asparaenum}
\end{theorem}

In particular, part \textup{(ii)} of Theorem~\ref{thm:main} applies on the line for every $V$ satisfying \eqref{eq:RH}. In dimension two it applies to every nonzero $V\in RH_2$.

The same $A$ must work for all $l$ in \eqref{eq:flat}. For instance, this holds if $\rho$ is bounded above and below by positive constants, or if $\rho(x)\asymp(1+|x|)^\alpha$ with $\alpha<1$. For $n\ge2$, even $V\in RH_n$ need not imply \eqref{eq:flat}. Indeed, $V(x)=x_1^2$ satisfies $\sup_BV\lesssim\avg VB$, but $\rho(x)\asymp(1+|x_1|)^{-1}$. Take $x=Re_2$ and $y=x+l\rho(x)e_1$. Then $\rho(y)/\rho(x)\asymp(1+l)^{-1}$, uniformly in $R$. Theorem~\ref{thm:main}\,\textup{(i)} applies here and also to $V(x)=x_1^2x_2^2$.

In \eqref{eq:polynomial} only the radii are compared. Condition \eqref{eq:G} always uses the heat kernel of the given potential $V$. Under \eqref{eq:A}, condition \eqref{eq:G} can also be written as
\begin{align*}
\sup_{x\ne y}\mathcal H_V(x,y)^{p\theta}\avg w{B_x}\avg\sigma{B_y}^{p-1}<\infty.
\end{align*}
The restriction $\theta<1$ is sharp. If $V=\mu^2$, $\mu>0$, and $w(x)=\e^{sx_1}$, either operator is bounded precisely for $|s|<p\mu$. The two endpoint weights satisfy \eqref{eq:A} and the bound in \eqref{eq:G} with $\theta=1$.

We give a test for \eqref{eq:H} that requires neither \eqref{eq:flat} nor \eqref{eq:polynomial}. Fix a sufficiently small $\tau>0$ and choose balls $B_i=B(z_i,\tau\rho(z_i))$ such that the balls $\frac14B_i$ cover $\R^n$ and the balls $\eta B_i$ are pairwise disjoint for some fixed $\eta>0$. Here $\lambda B$ denotes the concentric ball of radius $\lambda$ times that of $B$. Put
\begin{align}\label{eq:matrix}
k_t(i,j)=\avg{H_t\mathbf1_{B_j}}{B_i}=\frac1{|B_i|}\int_{B_i}\int_{B_j}p_t(x,y)\,\dd y\,\dd x.
\end{align}

\begin{theorem}\label{thm:matrix}
Assume \eqref{eq:RH} and let $1<p<\infty$. Then \eqref{eq:H} holds if and only if \eqref{eq:A} holds and
\begin{align}\tag{M}\label{eq:M}
\sum_{i\in F}w(B_i)\left(\sum_{j\in F}k_{t_i}(i,j)c_j\right)^p\le C\sum_{j\in F}w(B_j)c_j^p
\end{align}
for every finite index set $F$, every $t_i>0$ and every $c_j\ge0$, with $C$ independent of these choices.
\end{theorem}

The time $t_i$ may depend on the output ball but is the same for all inputs in that row. Only the masses $w(B_i)$ enter \eqref{eq:M}. Proposition~\ref{prop:product} gives an equivalent test without the coefficients $c_j$.

For a fixed weight, the test \eqref{eq:M} is needed at most at one exponent. Let $d$ denote the Agmon distance defined in Section~\ref{sec:pre}. Put
\begin{align*}
p_\infty(w)=\limsup_{d(x,y)\to\infty}\frac{|\log W(x)-\log W(y)|}{\log\left(\frac1{\mathcal H_V(x,y)}\right)}.
\end{align*}
Under \eqref{eq:A}, Theorem~\ref{thm:main} gives
\begin{align}\label{eq:threshold}
p>p_\infty(w)\quad\Longrightarrow\quad\eqref{eq:H}\quad\Longrightarrow\quad p\ge p_\infty(w).
\end{align}
To see this, use \eqref{eq:G} and \eqref{eq:nonsharp} in both orders of $x,y$. The denominator tends to infinity by \eqref{eq:shen} and $W(x)/W(y)$ is bounded for bounded $d(x,y)$ by \eqref{eq:localcomp}. Thus \eqref{eq:G} is equivalent to $p>p_\infty(w)$. Under \eqref{eq:flat} or \eqref{eq:polynomial} equality in the last inequality of \eqref{eq:threshold} is excluded.

For the Riesz transform an additional local estimate may be needed when $q<n$. For each $B=B(z,\tau\rho(z))$ let $h_B$ solve
\begin{align}\label{eq:hdef}
Lh_B=0\quad\text{in }8B,\qquad h_B=1\quad\text{on }\partial(8B).
\end{align}
We shall see that $1/2\le h_B\le1$. Put $b_B=\nabla\log h_B$.

\begin{theorem}\label{thm:rough}
Assume \eqref{eq:RH} and let $1<p<\infty$. Then \eqref{eq:R} holds if and only if \eqref{eq:A}, \eqref{eq:G} and the following estimate hold uniformly in $B=B(z,\tau\rho(z))$.
\begin{align}\tag{T}\label{eq:T}
\int_B|\varphi|^p|b_B|^pw\le C\int_B|\nabla\varphi|^pw,\qquad\varphi\in C_c^\infty(B).
\end{align}
In particular, \eqref{eq:R} implies \eqref{eq:H}.
\end{theorem}

If $q\ge n$, then $\|b_B\|_{L^\infty(B)}\lesssim\rho(z)^{-1}$ and \eqref{eq:T} follows from \eqref{eq:A}. For every $n\ge2$ we give an example with $V\in RH_{2n/3}$ and $w\in A_1$ for which \eqref{eq:H} holds and \eqref{eq:R} fails for every $1<p<\infty$.

We next give equivalent conditions in terms of heat estimates without assuming \eqref{eq:flat} or \eqref{eq:polynomial}. For a weight $v$ put
\begin{align*}
v\in A_{2,L}\quad\Longleftrightarrow\quad\sup_{t>0}\|(H_tv)(H_tv^{-1})\|_\infty<\infty.
\end{align*}

\begin{corollary}\label{cor:power}
Assume \eqref{eq:RH} and let $1<p<\infty$. The following are equivalent.
\begin{enumerate}
\item[\rm (i)] Conditions \eqref{eq:A} and \eqref{eq:G} hold.
\item[\rm (ii)] $H^*$ is bounded on $L^s(w)$ for some $1<s<p$.
\item[\rm (iii)] $H^*$ is bounded on $L^p(w^{1+\varepsilon})$ for some $\varepsilon>0$ such that $w^{1+\varepsilon}$ is locally integrable.
\item[\rm (iv)] Condition \eqref{eq:A} holds and $w^\beta\in A_{2,L}$ for some $\beta>1/p$.
\item[\rm (v)] For some $0<b<1$,
\begin{align*}
\sup_{t>0}\|\e^{-t(-\Delta+bV)}\|_{L^p(w)\to L^p(w)}<\infty.
\end{align*}
\item[\rm (vi)] For some $0<b<1$, the heat maximal operator of $-\Delta+bV$ is bounded on $L^p(w)$.
\end{enumerate}
If $q\ge n$ in \eqref{eq:RH}, each condition is equivalent to \eqref{eq:R}. In general, each condition together with \eqref{eq:T} is equivalent to \eqref{eq:R}.
\end{corollary}

Under \eqref{eq:RH} alone, the question whether \eqref{eq:H} implies \eqref{eq:G} amounts to asking whether the heat maximal estimate at $p$ always holds at some smaller exponent for the same weight. We leave this question open.

The main difficulty is the strict inequality $\theta<1$ in \eqref{eq:G}. In Lemma~\ref{lem:heatgreen} we compare $\mathcal H_V(x,y)$ with $|x-y|^{n-2}G(x,y)$, where $G$ is the Green function of $L$. For $|x-y|\ge\rho(x)$ their ratio and its reciprocal are bounded by $C(1+d(x,y))^D$, where $d$ is the Agmon distance defined in Section~\ref{sec:pre}. The strict inequality allows us to absorb this power. We then use the identity $G=Q+PG$, where $Q$ and $P$ are the Green and Poisson operators on small balls, averaged in the radius. For $R$ we show that boundedness of $\rho^{-1}L^{-1/2}$ allows an exponentially increasing factor in the sum $\sum_jP^jQ$. For $H^*$ we first deduce exponential decay of the powers of a positive operator from a maximal estimate in Lemma~\ref{lem:powers}. Under \eqref{eq:polynomial} we use induction on the degree of $F$. After normalizing $\sup\rho=1$, the polynomials $\rho(x)^{2/\alpha}F(x+\rho(x)\,\cdot)$ have limits of lower degree along subsequences for which $\rho(x)\to0$.

In Section~\ref{sec:pre} we give the local estimates. In Section~\ref{sec:heat} we prove Theorem~\ref{thm:matrix} and the heat estimates used in the proof of Corollary~\ref{cor:power}. Sections~\ref{sec:R} and~\ref{sec:poisson} deal with the local and global estimates for $R$, respectively. We complete the proof of Theorem~\ref{thm:main} in Section~\ref{sec:strict}. In Section~\ref{sec:comparison} we compare the two weight classes with $A_p$. In Section~\ref{sec:examples} we prove Corollary~\ref{cor:Bailey} and treat constant potentials. Section~\ref{sec:general} gives tests for arbitrary nonnegative potentials.

\section{Preliminaries}\label{sec:pre}

\subsection{Critical balls}
We first establish some estimates for the critical radius with uniform constants. For $n\ge3$, see also Shen \cite[Lemmas~1.2 and~1.4]{Shen95}.

Let $V\in RH_b$ with $b>1$. Then for every $E\subset B$ we have
\begin{align*}
\int_EV\le C\left(\frac{|E|}{|B|}\right)^{1-\frac1b}\int_BV.
\end{align*}
Take $E$ to be the outer annulus of relative thickness $\varepsilon$, where $\varepsilon>0$ is fixed and sufficiently small. Iterating the above inequality, we obtain the doubling property. Hence the reverse H\"older inequality also holds for cubes.

We next show that $V\in RH_{b+\eta}$ for some $\eta>0$. Fix a cube $Q$ and, for $s\ge s_0=\avg VQ$, take the maximal dyadic subcubes $Q_i$ such that $\avg V{Q_i}>s$. Note that these cubes cover $\{V>s\}\cap Q$ up to a set of measure zero and that their averages are bounded by $2^ns$. Thus
\begin{align*}
\int_{Q\cap\{V>s\}}V^b\lesssim s^{b-1}\sum_i\int_{Q_i}V\lesssim s^{b-1}\int_{Q\cap\{V>\frac s2\}}V.
\end{align*}
Here we used $\int_{Q_i\cap\{V\le s/2\}}V\le\frac12\int_{Q_i}V$ in the last inequality. Multiply both sides by $\eta s^{\eta-1}$ and integrate from $s_0$ to $N>s_0$. For $0<\eta\le1$, changing the order of integration gives
\begin{align*}
\int_QV^b\min\{V,N\}^\eta\le s_0^\eta\int_QV^b+C_b\eta\int_QV^b\min\{V,N\}^\eta.
\end{align*}
Choose $C_b\eta<1/2$ and let $N\to\infty$. Using the estimate at $b$, we obtain the desired inequality on cubes. By doubling, the same inequality holds on balls.

By \eqref{eq:RH} and the above self-improvement property, we can fix $q_1>\max\{1,n/2\}$ such that $V\in RH_{q_1}$. When $n\ge2$, we choose $q_1<n$. If $q\ge n$ in \eqref{eq:RH}, then we also have $V\in RH_{q_2}$ for some $q_2>n$. Set $\delta=2-n/q_1$ and $\Psi_x(r)=r^{2-n}\int_{B(x,r)}V$. By H\"older's inequality and the doubling property, there exists $D>0$ such that
\begin{align*}
\Psi_x(s)\lesssim\left(\frac sr\right)^\delta\Psi_x(r),\qquad\Psi_x(r)\lesssim\left(\frac rs\right)^D\Psi_x(s),\qquad0<s\le r.
\end{align*}
Consequently, $0<\rho(x)<\infty$ and, by continuity, $\Psi_x(\rho(x))=1$. Now let $a=\rho(x)$ and $r=|x-y|$. Since $\Psi_y(a+r)\lesssim(1+r/a)^D$, we have $\Psi_y(ca(1+r/a)^{-k})\le1$ for $k$ sufficiently large and $c$ sufficiently small. Interchanging $x,y$ in the resulting lower bound for the critical radius, we obtain
\begin{align}\label{eq:rho}
C^{-1}\left(1+\frac ra\right)^{-k}\le\frac{\rho(y)}a\le C\left(1+\frac ra\right)^\gamma,\qquad\gamma=\frac k{k+1}<1.
\end{align}
Indeed, $\rho(y)\lesssim a(1+r/\rho(y))^k$, and it suffices to consider the two cases $r\le\rho(y)$ and $r>\rho(y)$ separately. We also note that $\rho$ is upper semicontinuous. In fact, if $x_j\to x$, then by \eqref{eq:rho} the sequence $\rho(x_j)$ is bounded above and away from zero. By joint continuity, each limit point $s$ satisfies $\Psi_x(s)=1$, so that $s\le\rho(x)$. In particular, $\rho$ and $W$ are measurable.

For $s,t>0$, define
\begin{align*}
\kappa_s(t)=\begin{cases}s,&n=1,\\
1+\log^+\frac st,&n=2,\\
t^{2-n},&n\ge3.\end{cases}
\end{align*}
For $|u-x|\le Aa$ and $0<s\le Aa$, we have
\begin{align}
\int_{B(u,s)}V&\lesssim_As^{n-2}\left(\frac sa\right)^\delta,\notag\\
\int_{B(u,s)}\kappa_s(|u-v|)V(v)\,\dd v&\lesssim_A\left(\frac sa\right)^\delta.\label{eq:kato}
\end{align}
The first estimate follows by comparing $\Psi_u(s)$ with $\Psi_u(Aa)$. To prove the second, we multiply the first by $s$ if $n=1$. If $n\ge2$, we sum over the annuli of radii $2^{-j}s$. The sum is bounded by $C\sum_{j\ge0}(1+j)2^{-j\delta}(s/a)^\delta$, where we have included the logarithmic factor for $n=2$. Moreover, for each fixed $\beta>0$ we have
\begin{align}\label{eq:mass}
\int_{B(x,\beta a)}V\asymp_\beta a^{n-2},\qquad\|V\|_{L^{q_1}(B(x,\beta a))}\lesssim_\beta a^{\frac n{q_1}-2}.
\end{align}

Let $m(x)=1/\rho(x)$ and define
\begin{align*}
d(x,y)=\inf_{\Gamma:x\to y}\int_\Gamma m(u)\,|\dd u|,
\end{align*}
where the infimum is taken over all absolutely continuous curves joining the two points. By \eqref{eq:rho} we have
\begin{align}\label{eq:d}
c\big(\left(1+\frac ra\right)^{1-\gamma}-1\big)\le d(x,y)\le C\big(\left(1+\frac ra\right)^{k+1}-1\big).
\end{align}
We obtain the upper bound by taking the line segment $[x,y]$ and the lower bound by integrating $C^{-1}a^{-1}(1+|u-x|/a)^{-\gamma}$ along an arbitrary curve in the definition of the distance. In particular, $d(x,y)\asymp r/a$ for $r\le a$. Moreover, $1+r/\rho(x)$ and $\rho(x)/\rho(y)$ are both bounded by a constant times a fixed power of $1+d(x,y)$. See also \cite[Lemmas~2.1--2.3]{Bailey}.

Fix $0<\tau<1/16$ sufficiently small for the estimates below. We now construct the covering used in Theorem~\ref{thm:matrix}. Take a maximal family of pairwise disjoint balls $B(z_i,\eta\tau\rho(z_i))$ and set $B_i=B(z_i,\tau\rho(z_i))$. By maximality, for every $x\in\mathbb R^n$ the ball $B(x,\eta\tau\rho(x))$ intersects one of the selected balls $\eta B_i$. By \eqref{eq:rho}, $\rho(x)\asymp\rho(z_i)$ uniformly for $0<\eta\le1$. Hence $|x-z_i|\le C\eta\tau\rho(z_i)$. Taking $\eta$ sufficiently small, we get $x\in\tfrac14 B_i$ and consequently $\bigcup_i\tfrac14 B_i=\mathbb R^n$. By volume comparison and \eqref{eq:d}, there exists $D_0<\infty$ such that
\begin{align}\label{eq:pack}
\#\{i:d(x,z_i)\le l\}\lesssim(1+l)^{D_0}.
\end{align}
Indeed, the disjoint balls in question have radii bounded below by $c(1+l)^{-C}\rho(x)$ and are contained in $B(x,C(1+l)^C\rho(x))$. In particular, the covering has bounded overlap after any fixed dilation.

\subsection{Local weighted estimates}
We first show that in \eqref{eq:A} we can replace $\rho(x)$ by $A\rho(x)$ for any fixed $A>0$. Suppose the condition holds for radii up to $\beta\rho(x)$, where $0<\beta<A$. For each such ball $B$, by H\"older's inequality we have
\begin{align}\label{eq:subset}
\left(\frac{|E|}{|B|}\right)^p\le\frac{w(E)}{|B|}\avg\sigma B^{p-1}\lesssim\frac{w(E)}{w(B)},\qquad E\subset B.
\end{align}
The same estimate holds for $\sigma$ and $p'$. Cover $B(x,A\rho(x))$ by a bounded number of balls of radius $c_{A,\beta}\rho(x)$ with centers in the given ball. By \eqref{eq:rho} we may choose $c_{A,\beta}$ so small that the assumed estimate holds at all these centers. Join any two centers by a line segment and insert balls of the same radius along it, with consecutive centers at most one radius apart. Applying \eqref{eq:subset} to the intersections of consecutive balls, we see that the averages of $w$ on all the covering balls are comparable. The same holds for $\sigma$. Summing over the covering balls gives the desired estimate for radii up to $A\rho(x)$.

Combining \eqref{eq:A} and \eqref{eq:rho} with \eqref{eq:subset}, we see that for each fixed $A>0$,
\begin{align}\label{eq:localcomp}
\avg w{B(y,A\rho(y))}^{\frac1p}\asymp_AW(x)^{\frac1p}\asymp_A\avg\sigma{B(y,A\rho(y))}^{-\frac1{p'}},\qquad d(x,y)\le A.
\end{align}
In particular, $W$ and $1/W$ are both bounded on compact sets. For the classical Riesz transform $R_0=\nabla(-\Delta)^{-1/2}$ and the ball $D=B(x,A\rho(x))$, we shall use the estimate
\begin{align}\label{eq:localop}
\|Mf\|_{L^p(D,w)}+\|R_0f\|_{L^p(D,w)}\lesssim_A\|f\|_{L^p(D,w)},\qquad\operatorname{supp}f\subset D.
\end{align}
To see this, enclose $D$ in a cube of comparable size. By the preceding argument, all its subcubes satisfy the $A_p$ condition with a uniform constant. We reflect $w$ across the faces of the cube and extend it periodically. Under these reflections a smaller cube is mapped into a subcube of the same side length with multiplicity at most $2^n$. A larger cube can be covered by copies of the original cube with total volume comparable to that of the larger cube. Thus the extension belongs to $A_p$ with a uniform constant, and the estimate follows from the classical inequalities \cite{CF,Muck}.

\subsection{Heat kernels}
Let $h_t^0(z)=(4\uppi t)^{-n/2}\e^{-|z|^2/(4t)}$. We shall use the estimate $0\le p_t(x,y)\le h_t^0(x-y)$ and the identity
\begin{align}\label{eq:duhamel}
h_t^0(x-y)-p_t(x,y)=\int_0^t\int_{\R^n}h_{t-s}^0(x-z)V(z)p_s(z,y)\,\dd z\,\dd s.
\end{align}
For bounded $V$, these follow from the product formula and Duhamel's formula, respectively. For the truncated potentials $V\wedge j$, the kernels decrease as $j\to\infty$ and the corresponding forms increase to the form of $L$. By the Gaussian estimate, the doubling property and \eqref{eq:kato}, we can pass to the limit in \eqref{eq:duhamel} by dominated convergence. We give the estimates at both ends of the time integral below. For $t>0$ we use the continuous representatives of the kernels, as justified in the proof of Lemma~\ref{lem:heatlimit}.

\begin{lemma}\label{lem:heat}
There exist constants $\varepsilon_0>0$, $q_*<1$ and $\beta>0$ such that, with $a=\rho(x)$,
\begin{align}
p_t(x,y)&\gtrsim t^{-\frac n2}&&\text{if }|x-y|\le2\sqrt t,\quad\sqrt t\le\varepsilon_0a,\label{eq:lowerheat}\\
H_{a^2}\mathbf1(x)&\le q_*,\label{eq:kill}\\
H_t\mathbf1(x)&\le C\e^{-c\left(\frac{\sqrt t}a\right)^\beta}&&\text{if }t\ge a^2.\label{eq:survival}
\end{align}
\end{lemma}

\begin{proof}
For $|u-x|\le2a$ and $\sqrt s\le a$, it follows from \eqref{eq:kato} and the doubling property that
\begin{align*}
\int_{\R^n}h_s^0(u-z)V(z)\,\dd z\lesssim s^{-1}\left(\frac{\sqrt s}a\right)^\delta.
\end{align*}
Indeed, the integral over $B(u,\sqrt s)$ has the required bound. On the annuli of radii $2^j\sqrt s$ we gain an additional factor bounded by $C2^{Cj}\e^{-c4^j}$. In \eqref{eq:duhamel}, we bound the kernel with the larger time parameter by $Ct^{-n/2}$ and apply the preceding estimate to the other kernel. This gives
\begin{align*}
0\le h_t^0(x-y)-p_t(x,y)\lesssim t^{-\frac n2}\left(\frac{\sqrt t}a\right)^\delta\qquad(|x-y|\le2a,\quad t\le a^2).
\end{align*}
Taking $\varepsilon_0$ sufficiently small proves \eqref{eq:lowerheat}. We next integrate \eqref{eq:duhamel} in the first variable and use symmetry to get
\begin{align*}
1-H_{a^2}\mathbf1(x)=\int_0^{a^2}H_sV(x)\,\dd s\gtrsim a^{2-n}\int_{B(x,\frac{\varepsilon_0a}2)}V\gtrsim1.
\end{align*}
Here we have used $\varepsilon_0^2a^2/2\le s\le\varepsilon_0^2a^2$ and \eqref{eq:mass}.

To prove \eqref{eq:survival}, let $l=\sqrt t/a\ge1$ and choose $\eta>0$ such that $\gamma(1+\eta)<1$. By \eqref{eq:rho}, on $D=B(x,al^{1+\eta})$ we have $\rho\le b=Cal^{\gamma(1+\eta)}$. Set $k=\lfloor t/b^2\rfloor$. In the integral defining $H_{kb^2}\mathbf1(x)$, consider the positions at times $jb^2$, $1\le j\le k$. The part for which all these positions lie in $D$ is bounded by $q_*^k$ in view of \eqref{eq:kill} and $H_s\mathbf1\le1$. For the remaining part, we sum over the times at which the position is outside $D$. Thus
\begin{align*}
H_t\mathbf1(x)\le q_*^k+\sum_{j=1}^k\int_{D^c}h_{jb^2}^0(x-y)\,\dd y\le q_*^k+Ck\e^{-cl^{2\eta}}.
\end{align*}
Since $t/b^2\asymp l^{2-2\gamma(1+\eta)}$, this completes the proof.
\end{proof}

By \eqref{eq:lowerheat} and the semigroup property, for each fixed $A>0$ we have
\begin{align}\label{eq:chainheat}
p_t(x,y)\gtrsim_Aa^{-n}\qquad(|x-y|\le Aa,\quad a^2\le t\le2a^2).
\end{align}
Indeed, $\rho\asymp_Aa$ on $B(x,(A+1)a)$. Divide the line segment into $k$ equal parts, taking the time $t/k$ at each step. Choose $k$ sufficiently large depending on $A$ and the constants in \eqref{eq:rho} and \eqref{eq:lowerheat}. Integrate each intermediate variable over the ball of radius $\sqrt{t/k}/4$ centered at the corresponding division point. Each heat kernel is then bounded below by $c(t/k)^{-n/2}$. For fixed $x,y,t$, the same subdivision gives $p_t(x,y)>0$.

By the semigroup property, we have $p_t(x,y)\lesssim t^{-n/2}H_{t/2}\mathbf1(x)$. Taking the geometric mean of this bound and the free heat kernel bound, we deduce from \eqref{eq:survival} that
\begin{align}\label{eq:jointheat}
p_t(x,y)\le Ct^{-\frac n2}\e^{-c\frac{|x-y|^2}t-c\left(\frac{\sqrt t}{\rho(x)}\right)^\beta},\qquad t>0.
\end{align}
In particular, the Green function
\begin{align*}
G(x,y)=\int_0^\infty p_t(x,y)\,\dd t
\end{align*}
is finite for $x\ne y$ in all dimensions. Let $r=|x-y|$ and $a=\rho(x)$. Then
\begin{align}
G(x,y)&\asymp_A\kappa_a(r)&&\text{if }0<r\le Aa,\label{eq:Gnear}\\
G(x,y)&\lesssim_\eta a^{2-n}&&\text{if }r\ge\eta a,\quad\eta>0.\label{eq:Gaway}
\end{align}
For the upper bounds, we use \eqref{eq:jointheat} and split the integral defining the Green function at $a^2$. The integral from $a^2$ to infinity is at most $Ca^{2-n}$. For the lower bound, it follows from \eqref{eq:chainheat} that $G(x,y)\gtrsim_Aa^{2-n}$. If $r\le\varepsilon_0a/2$, we also have by \eqref{eq:lowerheat}
\begin{align*}
G(x,y)\gtrsim\int_{r^2}^{\varepsilon_0^2a^2}t^{-\frac n2}\,\dd t\asymp\begin{cases}a,&n=1,\\
\log\frac{\varepsilon_0a}r,&n=2,\\
r^{2-n},&n\ge3.\end{cases}
\end{align*}
By symmetry and the estimates \eqref{eq:Gnear} and \eqref{eq:Gaway}, we see that $G|f|$ is bounded for every bounded compactly supported $f$. Indeed, on the support of $f$ the critical radii are bounded above and away from zero, and the singularities of $\kappa_a$ are locally integrable.

\begin{lemma}\label{lem:heatlimit}
Suppose the potentials $V_j$ satisfy a uniform $RH_{q_1}$ bound for some $q_1>\max\{1,n/2\}$ and that $\int_{B(0,1)}V_j=1$. If $V_j\to U$ weakly in $L^{q_1}$ on bounded sets, then $U\in RH_{q_1}$ and
\begin{align*}
p_t^{V_j}(x,y)\longrightarrow p_t^U(x,y)
\end{align*}
locally uniformly in $(t,x,y)$ for $t>0$. Moreover, $G^{V_j}\to G^U$ and $\mathcal H_{V_j}\to\mathcal H_U$ locally uniformly off the diagonal.
\end{lemma}

\begin{proof}
The reverse H\"older inequality follows by weak lower semicontinuity and convergence of the averages. By doubling, the masses of $B(0,R)$ for $R\ge1$ are bounded by $CR^D$ uniformly in $j$. Since $\Psi_0(1)=1$, the inequality $1\le\rho(0)\le C$ follows from the estimates for $\Psi_0$. Thus \eqref{eq:rho} bounds the critical radii uniformly from above and away from zero on each compact set. As in the proof of \eqref{eq:lowerheat}, we obtain
\begin{align*}
\int_0^\varepsilon(h_s^0*V_j)(x)\,\dd s\lesssim_K\varepsilon^{\frac\delta2},\qquad x\in K,\quad0<\varepsilon<1,
\end{align*}
for every compact set $K$. The same estimate holds for $U$. Here $\delta=2-n/q_1$.

Fix $0<t_0\le t\le t_1$ and $0<\varepsilon<\min\{1,t_0/4\}$. In the product $H_\varepsilon H_{t-2\varepsilon}H_\varepsilon$, replace the first and last factors by the free heat semigroup. The middle kernel is bounded by $C_{t_0}$, and for either endpoint $x\in K$ we obtain from \eqref{eq:duhamel}
\begin{align*}
\int_{\R^n}\big(h_\varepsilon^0(x-z)-p_\varepsilon^{V_j}(x,z)\big)\,\dd z\le\int_0^\varepsilon(h_s^0*V_j)(x)\,\dd s\lesssim_K\varepsilon^{\frac\delta2}.
\end{align*}
Thus, uniformly for $x,y\in K$,
\begin{align*}
p_t^{V_j}(x,y)=\langle h_\varepsilon^0(x-\cdot),H_{t-2\varepsilon}^{V_j}h_\varepsilon^0(y-\cdot)\rangle+O_{K,t_0}(\varepsilon^{\frac\delta2}).
\end{align*}
For fixed $\varepsilon$, the inner products are continuous in $t$ by strong continuity in $L^2$ and uniformly Lipschitz in $x,y$ by contractivity in $L^2$. As the time in the two outer factors tends to zero, the inner products converge locally uniformly. This gives continuous representatives which are equicontinuous in the space variables. The same argument applies to $U$ and to the truncations $V_j\wedge k$, using $V_j$ in the error estimate. For a single potential satisfying \eqref{eq:RH}, we need only the local estimate for small times, without any normalization.

It follows from Duhamel's formula that
\begin{align*}
&p_t^{V_j}(x,y)-p_t^U(x,y)\\
&\quad=\int_0^t\int p_{t-s}^U(x,z)(U(z)-V_j(z))p_s^{V_j}(z,y)\,\dd z\,\dd s,
\end{align*}
first for bounded potentials and then by truncation. For $t$ in a compact subinterval of $(0,\infty)$, the integrals over $s<\varepsilon$ and $t-s<\varepsilon$ are both $O_K(\varepsilon^{\delta/2})$. In the remaining integral, the part over $|z|>R$ tends to zero uniformly as $R\to\infty$ by the Gaussian estimate and doubling. On $|z|\le R$ the products of the two kernels form a bounded equicontinuous family of functions of $z$. Hence this family is relatively compact in $L^{q_1'}(B(0,R))$. The desired locally uniform convergence now follows from weak convergence.

Now consider a compact set of pairs with $x\ne y$. By \eqref{eq:jointheat} we have
\begin{align*}
t^{\frac n2}p_t^{V_j}(x,y)\le C\e^{-\frac ct-ct^{\frac\beta2}}.
\end{align*}
Thus in the integral defining $G^{V_j}$ and the supremum defining $\mathcal H_{V_j}$, we can make the contributions from small and large times uniformly small. This proves both convergence assertions.
\end{proof}

\subsection{Green functions and positive solutions}
Recall that the solution of \eqref{eq:hdef} minimizes the quadratic form on $1+W_0^{1,2}(8B)$. On a ball of radius $l$, the Dirichlet Green kernel of $-\Delta$ is bounded by $C\kappa_l(|u-v|)$. When $n\ge3$, this follows from the estimate for the free Green kernel. When $n=2$, we compare with the disk of radius $2l$ centered at the pole. For $n=1$ we use the Green function of an interval. Now let $B=B(z,\tau a)$ with $a=\rho(z)$. By the maximum principle and \eqref{eq:kato} we have
\begin{align}\label{eq:hpos}
0\le1-h_B(u)\lesssim\int_{8B}\kappa_{16\tau a}(|u-v|)V(v)\,\dd v\lesssim\tau^\delta,\qquad u\in8B.
\end{align}
Choose $\tau$ sufficiently small so that $1/2\le h_B\le1$. For $n\ge2$, set $t_0=nq_1/(n-q_1)>n$. Applying the interior $W^{2,q_1}$ estimate to $\Delta h_B=Vh_B$ and using the Sobolev embedding theorem, we see that for $0<\alpha<\delta$,
\begin{align}\label{eq:hreg}
a^\alpha[h_B]_{C^\alpha(4B)}+a^{1-\frac n{t_0}}\|b_B\|_{L^{t_0}(4B)}\lesssim_\tau1.
\end{align}
If $q\ge n$ in \eqref{eq:RH}, we may take $q_2>n$ to obtain $\|b_B\|_{L^\infty(4B)}\lesssim_\tau a^{-1}$. On the line, the same estimate follows directly from $h_B''=Vh_B$ and the equality of the two endpoint values, since $\|h_B'\|_\infty\le\int_{8B}V\lesssim_\tau a^{-1}$. In this case \eqref{eq:hreg} holds with $t_0=\infty$ and $0<\alpha<1$.

Let $u$ be a locally bounded weak solution of $Lu=0$. In the weak equations for $u$ and $h_B$, take $h_B\psi$ and $u\psi$ as test functions, respectively. Subtracting the two equalities, we obtain
\begin{align}\label{eq:quotient}
\operatorname{div}\left(h_B^2\nabla\left(\frac u{h_B}\right)\right)=0.
\end{align}
Thus we can apply Harnack's inequality for uniformly elliptic equations to positive solutions on these balls. The same calculation applies in $\R^{n+1}$ if we take $V$ and $h_B$ to be independent of the last variable. In both cases we can approximate the bounded compactly supported Sobolev test functions used above by uniformly bounded smooth functions, with convergence in $W^{1,2}$ and almost everywhere. Since $V\in L^1_{\mathrm{loc}}$, we may apply the dominated convergence theorem to the potential terms. We shall also use the interior $C^{1,\alpha}$ estimate for equations in divergence form with $C^\alpha$ coefficients. For these elliptic estimates, see \cite[Chapters~8 and~9]{GT}.

We next verify the weak equation satisfied by $G$ off the diagonal. Let $f_\varepsilon$ be the normalized characteristic function of $B(y,\varepsilon)$ and set $u=(L+s^2)^{-1}f_\varepsilon$, $s>0$. Take a cutoff function $\chi$ supported away from $y$. For $\varepsilon$ sufficiently small, testing the equation with $\chi^2u$ yields
\begin{align*}
\int\chi^2\big(|\nabla u|^2+(V+s^2)u^2\big)\le4\int|\nabla\chi|^2u^2.
\end{align*}
On compact sets away from the pole, it follows from \eqref{eq:jointheat} that $u$ is uniformly bounded and converges to $G(\cdot,y)$ as we let $\varepsilon\downarrow0$ and then $s\downarrow0$. Passing to the limit weakly in $W^{1,2}$ on compact subsets and using dominated convergence for the potential term, we obtain $LG(\cdot,y)=0$ off the pole. The proof in $\R^{n+1}$ is the same. The additional free heat kernel in the last variable gives the Gaussian factor in the full distance even if the first $n$ coordinates of the two points coincide.

Let $r=|x-y|$ and $d=d(x,y)$. We shall prove that for $d$ sufficiently large,
\begin{align}\label{eq:Gdecay}
c\e^{-Cd}\le r^{n-2}G(x,y)\le C\e^{-cd}.
\end{align}
For the case $n\ge3$, see Shen \cite{Shen99} and Mayboroda and Poggi \cite[(1.1)]{MP}. We give a proof which also applies to $n=1,2$.

For the lower bound, take a curve of $d$-length at most $2d$. Starting at $x$, follow the curve until it first reaches a fixed small $d$-distance from $y$. Divide this part of the curve into $O(1+d)$ pieces of sufficiently small $d$-length. By \eqref{eq:d}, each piece lies in a critical ball of small fixed relative radius whose eightfold dilation does not contain $y$. Applying Harnack's inequality and \eqref{eq:Gnear}, we obtain
\begin{align*}
G(x,y)\gtrsim\e^{-Cd}\rho(y)^{2-n}.
\end{align*}
Since $r/\rho(y)$ and its reciprocal are each bounded by a constant multiple of a fixed power of $1+d$, we obtain the lower bound in \eqref{eq:Gdecay}.

For $0<b<1$, let $G^{bV}$ denote the Green function of $-\Delta+bV$. We shall also prove
\begin{align}\label{eq:greenb}
G(x,y)\le C\e^{-c(1-b)d}G^{bV}(x,y).
\end{align}
Let $B=B(z,\tau\rho(z))$ and assume that $y\notin\overline{8B}$. This suffices for the iteration below. Indeed, \eqref{eq:d} gives a uniform bound for $d(z,u)$ on $\overline{8B}$, whereas the centers in the iteration stay at a distance of at least $d/2$ from $y$ for large $d$. Take $u=G^{bV}(\cdot,y)$ when $0<b<1$ and $u=1$ when $b=0$. Denote by $Q^D$ the Green operator for $L$ in $D$ with zero boundary values, and let $h$ be the solution of $Lh=0$ in $4B$ with boundary value one. As in \eqref{eq:hpos}, we have $h\ge1/2$. By scaling, the Dirichlet Green function of $-\Delta$ on $4B$ with pole at $z$ is bounded below on $B$ by $c_\tau\rho(z)^{2-n}$. Hence by \eqref{eq:mass} we have
\begin{align*}
Q^{4B}V(z)=1-h(z)\gtrsim_\tau\rho(z)^{2-n}\int_BVh\gtrsim_\tau1.
\end{align*}
Applying Harnack's inequality to $u$ and using domain monotonicity, we obtain
\begin{align*}
Q^{8B}(Vu)(z)\ge(\inf_{4B}u)Q^{4B}V(z)\gtrsim u(z).
\end{align*}
Note that the Harnack constant is uniform since $bV\le V$ in \eqref{eq:hpos}. Since $Lu=(1-b)Vu$, the solution of $Lv=0$ in $8B$ with boundary values $u$ satisfies
\begin{align*}
v(z)=u(z)-(1-b)Q^{8B}(Vu)(z)\le(1-c(1-b))u(z).
\end{align*}
Comparing $G(\cdot,y)$ with the product of $v$ and the maximum of $G(\cdot,y)/u$ on the boundary, we obtain
\begin{align*}
\frac{G(z,y)}{u(z)}\le(1-c(1-b))\sup_{\partial(8B)}\frac{G(\cdot,y)}u.
\end{align*}
At each step the distance to $y$ changes by at most a constant $C_0\ge1$ by \eqref{eq:d}. For $d$ sufficiently large, we iterate the above inequality $\lfloor d/(2C_0)\rfloor$ times. When $b>0$, applying $G\le G^{bV}$ at the final points gives \eqref{eq:greenb}. For bounded $d$ the same estimate follows directly from this domination. When $b=0$, each final point $v$ satisfies $d(v,y)\ge d/2$. Thus $G(v,y)\lesssim\rho(y)^{2-n}$ by \eqref{eq:Gaway} and symmetry. Absorbing the power of $r/\rho(y)$ into the exponential, we obtain the upper bound in \eqref{eq:Gdecay}.

It follows from \eqref{eq:quotient} and symmetry that if $d(x,y)$ is sufficiently large, then for $u\in B(x,\tau\rho(x))$ and $v\in B(y,\tau\rho(y))$ we have
\begin{align}\label{eq:Glocal}
G(u,v)\asymp G(x,y),\qquad|d(u,v)-d(x,y)|\lesssim1.
\end{align}

\section{The heat maximal operator}\label{sec:heat}

\subsection{Averages at a fixed time}
The following lemma allows us to average the heat kernel over both the input and the output balls at a fixed time.

\begin{lemma}\label{lem:sametime}
Let $B=B(z,\tau\rho(z))$, $x\in\frac14B$ and $y\notin2B$. Then for every $t>0$,
\begin{align}\label{eq:heatmean}
p_t(x,y)\lesssim\frac1{|B|}\int_Bp_t(u,y)\,\dd u,\qquad p_t(x,y)\lesssim\rho(z)^{-2}G(x,y).
\end{align}
\end{lemma}

\begin{proof}
Set $a=\rho(z)$ and $r=c\tau a$, where $c>0$ is sufficiently small. Extend $p_s(u,y)$ by zero for $s\le0$. Note that in $B(x,r)\times\R$ the extended function is a subsolution of the free heat equation, since the pole $(y,0)$ lies outside the cylinder and the Gaussian estimate implies that the initial trace vanishes there. By the parabolic mean value inequality, we have
\begin{align}\label{eq:submean}
p_t(x,y)\lesssim r^{-n-2}\int_0^{r^2}\int_{B(x,r)}p_{t-s}(u,y)\,\dd u\,\dd s.
\end{align}
For completeness, we give the proof of this inequality. If $(\partial_s-\Delta)v\le0$ and $v\ge0$, multiply the inequality by a smooth cutoff function $\chi$ supported in the cylinder of radius $r$ and equal to one in the cylinder of radius $r/2$ at the top. Then
\begin{align*}
(\partial_s-\Delta)(\chi v)\le v(\partial_s+\Delta)\chi-2\operatorname{div}(v\nabla\chi).
\end{align*}
Convolve both sides with the free heat kernel and integrate by parts. On the support of the derivatives of $\chi$, the kernel and its gradient at the top center are bounded by $Cr^{-n}$ and $Cr^{-n-1}$, respectively. Hence we obtain \eqref{eq:submean}.

Now for $u\in B(x,r)$ and $0<s\le r^2$, we have $B(u,\sqrt s)\subset B$. By \eqref{eq:lowerheat}, $H_s\mathbf1_B(u)\gtrsim1$. Thus for $s<t$,
\begin{align*}
\int_{B(x,r)}p_{t-s}(u,y)\,\dd u\lesssim H_{t-s}(H_s\mathbf1_B)(y)=\int_Bp_t(u,y)\,\dd u.
\end{align*}
Combining this with the parabolic mean value inequality gives the first estimate. For the second, we integrate the heat kernel on the right of \eqref{eq:submean} over all positive times and apply Harnack's inequality to $G(\cdot,y)$ on $B(x,r)$.
\end{proof}

\subsection{The supremum of the normalized heat kernel}
Let $a=\rho(x)$ and $r=|x-y|$. For $0<r\le a$, it follows from \eqref{eq:chainheat} and \eqref{eq:Gnear} that
\begin{align*}
\mathcal H_V(x,y)\asymp1,\qquad r^{n-2}G(x,y)\asymp\begin{cases}\frac ar,&n=1,\\
1+\log\frac ar,&n=2,\\
1,&n\ge3.\end{cases}
\end{align*}
Thus in dimensions one and two we shall compare these two quantities only away from the diagonal.

\begin{lemma}\label{lem:heatgreen}
Let $r=|x-y|$ and $d=d(x,y)$. Then there exist constants $C,D>0$ such that for $r\ge\rho(x)$,
\begin{align}\label{eq:heatgreen}
\frac{r^{n-2}G(x,y)}{C(1+d)^D}\le\mathcal H_V(x,y)\le C(1+d)^Dr^{n-2}G(x,y).
\end{align}
Moreover, for all $x\ne y$,
\begin{align}\label{eq:shen}
c\e^{-Cd(x,y)}\le\mathcal H_V(x,y)\le C\e^{-cd(x,y)}.
\end{align}
For each $0<b<1$, we have
\begin{align}\label{eq:gcompare}
\mathcal H_V(x,y)\le C_b\e^{-c(1-b)d(x,y)}\mathcal H_{bV}(x,y),\qquad\mathcal H_{bV}(x,y)\le\mathcal H_V(x,y)^b.
\end{align}
\end{lemma}

\begin{proof}
Let $a=\rho(x)$. When $d$ is bounded, it follows from \eqref{eq:d} that $r\lesssim a$. Hence $\mathcal H_V(x,y)\asymp1$ by \eqref{eq:chainheat}, and $r^{n-2}G(x,y)\asymp1$ by \eqref{eq:Gnear} if $r\ge a$.

Now suppose that $d$ is sufficiently large, so that $r\ge a$. Set $t=r^2u$ and $F(u)=(4\uppi r^2u)^{n/2}p_{r^2u}(x,y)$. Then
\begin{align*}
\mathcal H_V(x,y)=\sup_{u>0}F(u),\qquad r^{n-2}G(x,y)=(4\uppi)^{-\frac n2}\int_0^\infty F(u)u^{-\frac n2}\,\dd u.
\end{align*}
By \eqref{eq:jointheat}, we have $F(u)\le C\exp(-c/u-cu^{\beta/2})$. For $M\ge2$, let $E_M=(0,1/M)\cup(M,\infty)$. Then
\begin{align*}
\sup_{u\in E_M}F(u)+\int_{E_M}F(u)u^{-\frac n2}\,\dd u\lesssim\e^{-cM}+\e^{-cM^{\frac\beta2}}.
\end{align*}
Indeed, on each of the two intervals we split each exponential into two equal factors, keep one in the integral and estimate the other by its supremum. Take $M=(1+d)^l$ with $l\min\{1,\beta/2\}>1$. By the lower bound in \eqref{eq:Gdecay}, the left-hand side of the above inequality is at most $r^{n-2}G(x,y)/2$ for sufficiently large $d$. Hence
\begin{align*}
r^{n-2}G(x,y)\lesssim\mathcal H_V(x,y)\int_{\frac1M}^Mu^{-\frac n2}\,\dd u\lesssim(1+d)^D\mathcal H_V(x,y).
\end{align*}
Conversely, for $1/M\le u\le M$ it follows from \eqref{eq:heatmean} with $z=x$ that
\begin{align*}
F(u)\lesssim\frac{(r^2u)^{\frac n2}}{a^2}G(x,y)\le M^{\frac n2}\left(\frac ra\right)^2r^{n-2}G(x,y).
\end{align*}
Combining this estimate with the bound for the supremum on the two tails and using \eqref{eq:d}, we obtain \eqref{eq:heatgreen}. Together with \eqref{eq:Gdecay} this gives \eqref{eq:shen}.

Fix $0<b<1$. The estimates for $\Psi_x$ give $\rho(x)\le\rho_{bV}(x)\lesssim_b\rho(x)$, so the two distances are comparable. By \eqref{eq:d}, if $d$ is sufficiently large depending on $b$, then $r\ge\rho_{bV}(x)\ge\rho(x)$. Applying \eqref{eq:heatgreen} to both potentials and using \eqref{eq:greenb}, we see that the ratio $\mathcal H_V/\mathcal H_{bV}$ is bounded by $C_b(1+d)^D\e^{-c(1-b)d}$. Decreasing $c$ to absorb the power of $1+d$ and using $p_t^V\le p_t^{bV}$ for bounded $d$, we obtain the first inequality in \eqref{eq:gcompare}.

To prove the second inequality, we first show by H\"older's inequality that
\begin{align*}
p_t^{bV}(x,y)\le p_t(x,y)^bh_t^0(x-y)^{1-b}.
\end{align*}
Assume first that $V$ is bounded. In the integral defining the kernel of $(\e^{t\Delta/k}\e^{-tbV/k})^k$, the integrand is the weighted geometric mean, with exponents $b,1-b$, of the corresponding integrands for $V$ and $0$. Apply H\"older's inequality first in the intermediate variables and then to the averages over two balls about the endpoints. Passing to the strong limit in $L^2$ and letting the radii of the balls tend to zero, we obtain the above inequality by continuity. For general $V$, use the approximation $V\wedge j\uparrow V$. Multiplying both sides by $(4\uppi t)^{n/2}$ and taking the supremum over $t$ completes the proof.
\end{proof}

It follows from \eqref{eq:shen} that condition \eqref{eq:G} is equivalent to
\begin{align}\label{eq:exp}
\sup_{x\ne y}\e^{\varepsilon d(x,y)}\mathcal H_V(x,y)\left(\frac{W(x)}{W(y)}\right)^{\frac1p}<\infty\qquad\text{for some }\varepsilon>0.
\end{align}
Indeed, we use $\mathcal H_V^{1-\theta}\lesssim\e^{-c(1-\theta)d}$ in one direction and $\mathcal H_V^{\theta-1}\lesssim\e^{C(1-\theta)d}$ in the other. Under \eqref{eq:A}, it suffices by \eqref{eq:localcomp} to consider pairs for which $d$ is large. For large $d$, we may use \eqref{eq:heatgreen} to replace $\mathcal H_V$ in \eqref{eq:exp} by $|x-y|^{n-2}G(x,y)$ after decreasing $\varepsilon$. In particular, if $n\ge3$ and \eqref{eq:A} holds, we may equivalently use $|x-y|^{n-2}G(x,y)$ in \eqref{eq:G} with a possibly different $\theta<1$. To see this, we apply \eqref{eq:Gnear} to the remaining pairs and use \eqref{eq:Gdecay} to pass from one exponent to the other as above.

\subsection{The test on critical balls}
\begin{proof}[Proof of Theorem~\ref{thm:matrix}]
Assume first that \eqref{eq:H} holds. Let $D=B(x,r)$ with $r\le c\rho(x)$. It follows from \eqref{eq:lowerheat} at time $r^2$ that $H^*f\gtrsim\avg{|f|}D$ on $D$. Take $f=\min\{\sigma,k\}\mathbf1_D$. Since $f^pw\le f$, we obtain
\begin{align*}
w(D)\avg fD^p\lesssim\int_Df.
\end{align*}
Dividing by $\int_Df$ and passing to the limit, we obtain \eqref{eq:A} on these balls. The local comparison argument in Section~\ref{sec:pre} then gives \eqref{eq:A} on all the required balls.

Now for a finite set $F$, take $f=\sum_{j\in F}c_j\mathbf1_{B_j}$. By H\"older's inequality, \eqref{eq:A}, the bounded overlap of the balls and \eqref{eq:H}, we obtain
\begin{align*}
\sum_{i\in F}w(B_i)\left(\sum_{j\in F}k_{t_i}(i,j)c_j\right)^p&\le\sum_{i\in F}w(B_i)\avg{H^*f}{B_i}^p\\
&\lesssim\int_{\R^n}(H^*f)^pw\lesssim\sum_{j\in F}w(B_j)c_j^p.
\end{align*}

Conversely, suppose that \eqref{eq:A} and \eqref{eq:M} hold. For nonnegative $c_j$, we take the supremum separately in each row and then let the finite sets increase to the full index set. Thus
\begin{align}\label{eq:matrixmax}
\sum_iw(B_i)\left(\sup_{t>0}\sum_jk_t(i,j)c_j\right)^p\lesssim\sum_jw(B_j)c_j^p.
\end{align}
Now fix $x\in\frac14B_i$ and set $d_{ij}=d(z_i,z_j)$. If $d_{ij}$ is larger than a fixed constant $C_0$, the balls $2B_i$ and $2B_j$ are disjoint. Applying Lemma~\ref{lem:sametime} twice, we obtain
\begin{align*}
p_t(x,y)\lesssim\frac{k_t(i,j)}{|B_j|},\qquad y\in\frac14B_j.
\end{align*}
For $d_{ij}\le C_0$, all the balls $B_j$ are contained in a fixed dilation $AB_i$ by \eqref{eq:d}. Since $H^*g\lesssim Mg$ by the Gaussian estimate, we have
\begin{align*}
H^*f(x)\lesssim M(f\mathbf1_{AB_i})(x)+\sup_{t>0}\sum_jk_t(i,j)\avg{|f|}{B_j}.
\end{align*}
We now apply \eqref{eq:localop} and \eqref{eq:matrixmax}, and sum over $i$. The desired estimate follows since
\begin{align*}
\sum_jw(B_j)\avg{|f|}{B_j}^p\lesssim\sum_j\int_{B_j}|f|^pw\lesssim\|f\|_{L^p(w)}^p.
\end{align*}
\end{proof}

By \eqref{eq:localcomp}, the weight $W$ satisfies \eqref{eq:A} in place of $w$ and we have $\int_{B_i}W\asymp w(B_i)$. Thus under \eqref{eq:A},
\begin{align}\label{eq:smoothweight}
H^*\text{ is bounded on }L^p(w)\quad\Longleftrightarrow\quad H^*\text{ is bounded on }L^p(W).
\end{align}
By the same argument, the criterion is independent of the choice of the covering.

\subsection{A test involving only ball masses and heat integrals}
We next show how to eliminate the coefficients $c_j$ in \eqref{eq:M} by a finite calculation. Fix $F$ and $t_i$ and set
\begin{align*}
A_{ij}=k_{t_i}(i,j)\left(\frac{w(B_i)}{w(B_j)}\right)^{\frac1p}.
\end{align*}

\begin{proposition}\label{prop:product}
Let $\lambda_{ij}\ge0$ with $\sum_{i,j\in F}\lambda_{ij}=1$ and set $r_i=\sum_j\lambda_{ij}$ and $s_j=\sum_i\lambda_{ij}$. Then \eqref{eq:M} is equivalent to the inequality
\begin{align}\label{eq:product}
\prod_{\lambda_{ij}>0}\left(\frac{A_{ij}r_i^{\frac1{p'}}s_j^{\frac1p}}{\lambda_{ij}}\right)^{\lambda_{ij}}\le C
\end{align}
for every finite set $F$, all $t_i>0$ and all such $\lambda_{ij}$. In particular, for $p=2$, we may equivalently require that the largest eigenvalue of $A^{\mathsf T}A$ be uniformly bounded.
\end{proposition}

\begin{proof}
For fixed $F$ and $t_i$, the best constant in \eqref{eq:M} is $\|A\|_{\ell^p\to\ell^p}^p$. The required bound must be uniform in these choices. Applying the weighted arithmetic-geometric mean inequality, we see that the product in \eqref{eq:product} is bounded by
\begin{align*}
\sum_{i,j}A_{ij}r_i^{\frac1{p'}}s_j^{\frac1p}\le\|A\|_{\ell^p\to\ell^p}.
\end{align*}
Conversely, take positive vectors $u,v$ satisfying $\sum_iu_i^{p'}=\sum_jv_j^p=1$ and let $S=\sum_{i,j}u_iA_{ij}v_j$, $\lambda_{ij}=u_iA_{ij}v_j/S$. Then the product on the left-hand side is equal to
\begin{align*}
S\prod_i\left(\frac{r_i}{u_i^{p'}}\right)^{\frac{r_i}{p'}}\prod_j\left(\frac{s_j}{v_j^p}\right)^{\frac{s_j}p}.
\end{align*}
Each product is at least one by the arithmetic-geometric mean inequality applied to its reciprocal. Taking the supremum over $u,v$ completes the proof.
\end{proof}

\subsection{Comparison with the Green function}
We first establish the following estimate, which also applies to the kernel of $\rho^{-1}L^{-1/2}$.

\begin{lemma}\label{lem:tails}
Assume that \eqref{eq:A} and \eqref{eq:G} hold. Then for each fixed $c_0>0$, the operator
\begin{align*}
f\longmapsto\rho(x)^{-2}\int_{|x-y|\ge c_0\rho(x)}G(x,y)|f(y)|\,\dd y
\end{align*}
is bounded on $L^p(w)$.
\end{lemma}

\begin{proof}
Let $a_i=\rho(z_i)$ and $r_{ij}=|z_i-z_j|$. If $d_{ij}=d(z_i,z_j)$ is bounded, then on the indicated region with $x\in B_i$ and $y\in B_j$ the kernel is bounded by $Ca_i^{-n}$ in view of \eqref{eq:Gaway}. In this case we apply \eqref{eq:localop} on a fixed dilation of $B_i$. For large $d_{ij}$, it follows from \eqref{eq:Glocal} and H\"older's inequality that the operator norm from $L^p(B_j,w)$ to $L^p(B_i,w)$ is bounded by
\begin{align*}
&Ca_i^{-2}G(z_i,z_j)w(B_i)^{\frac1p}\sigma(B_j)^{\frac1{p'}}\\
&\quad\lesssim\left(\frac{a_i}{r_{ij}}\right)^{\frac np-2}\left(\frac{a_j}{r_{ij}}\right)^{\frac n{p'}}r_{ij}^{n-2}G(z_i,z_j)\left(\frac{W(z_i)}{W(z_j)}\right)^{\frac1p}\\
&\quad\lesssim(1+d_{ij})^D\e^{-\varepsilon d_{ij}}
\end{align*}
for some $D,\varepsilon>0$, where we have used \eqref{eq:localcomp}, \eqref{eq:d}, \eqref{eq:heatgreen} and \eqref{eq:exp}. By \eqref{eq:pack}, the row and column sums of the last matrix are uniformly bounded. The assertion follows from the boundedness of this matrix on $\ell^p$ and the bounded overlap of the balls.
\end{proof}

\begin{proposition}\label{prop:heatgeneral}
Assume \eqref{eq:RH}. If \eqref{eq:A} and \eqref{eq:G} hold, then \eqref{eq:H} holds. Conversely, even the weaker estimate
\begin{align}\label{eq:uniform}
\sup_{t>0}\|H_t\|_{L^p(w)\to L^p(w)}<\infty
\end{align}
implies \eqref{eq:A} and
\begin{align}\label{eq:poly}
\mathcal H_V(x,y)\left(\frac{W(x)}{W(y)}\right)^{\frac1p}\lesssim(1+d(x,y))^D
\end{align}
for some $D<\infty$. In particular, we have \eqref{eq:nonsharp}.
\end{proposition}

\begin{proof}
For $x\in\frac14B_i$, we use $H^*(f\mathbf1_{2B_i})\lesssim M(f\mathbf1_{2B_i})$ and \eqref{eq:localop} to estimate the local part. For $y\notin2B_i$, we apply the second inequality in \eqref{eq:heatmean} and Lemma~\ref{lem:tails}. This proves sufficiency.

Now assume that \eqref{eq:uniform} holds. Since the test on small balls in the proof of Theorem~\ref{thm:matrix} involves only $H_{r^2}$, we still have \eqref{eq:A}. It suffices to consider the case where $d=d(x,y)$ is large. Let $a=\rho(x)$, $b=\rho(y)$, $D_x=B(x,\tau a)$ and $D_y=B(y,\tau b)$. Applying \eqref{eq:heatmean} twice and then using \eqref{eq:uniform}, we obtain
\begin{align*}
p_t(x,y)&\lesssim\frac1{|D_x||D_y|}\int_{D_x}H_t\mathbf1_{D_y}(u)\,\dd u\\
&\lesssim\frac{\sigma(D_x)^{\frac1{p'}}w(D_y)^{\frac1p}}{|D_x||D_y|}\lesssim a^{-\frac np}b^{-\frac n{p'}}\left(\frac{W(y)}{W(x)}\right)^{\frac1p}.
\end{align*}
Here we used \eqref{eq:localcomp} in the last inequality. Take $T=C_1a^2(1+d)^l$ with $l\beta/2>1$. By \eqref{eq:jointheat} and the lower bound in \eqref{eq:shen}, we have
\begin{align*}
\sup_{t>T}(4\uppi t)^{\frac n2}p_t(x,y)\le\frac12\mathcal H_V(x,y)
\end{align*}
if $C_1$ is sufficiently large. Thus we need only take the supremum over $0<t\le T$. Applying the preceding estimate for the heat kernel on this interval, we obtain
\begin{align}\label{eq:timebound}
\mathcal H_V(x,y)\left(\frac{W(x)}{W(y)}\right)^{\frac1p}\lesssim\left(\frac T{a^2}\right)^{\frac n2}\left(\frac ab\right)^{\frac n{p'}}.
\end{align}
By \eqref{eq:d}, the right-hand side of \eqref{eq:timebound} is bounded by $C(1+d)^D$. This proves \eqref{eq:poly}, which together with $\mathcal H_V^\varepsilon\lesssim\e^{-c\varepsilon d}$ implies \eqref{eq:nonsharp}.
\end{proof}

\section{Local estimates for the Riesz transform}\label{sec:R}

Let $J=L^{-1/2}$ and denote its kernel by $J(x,y)$. For any bounded function $f$ with compact support, $G|f|$ is bounded by \eqref{eq:Gnear} and \eqref{eq:Gaway}. Since the $L^2$ null space of $L$ is trivial, it follows from the spectral theorem that
\begin{align}
\|Jf\|_2^2&\le\int_{\R^n}|f|G|f|<\infty,\notag\\
\|\nabla Jf\|_2^2+\|\sqrt VJf\|_2^2&=\|f\|_2^2.\label{eq:form}
\end{align}
Let $a=\rho(x)$ and $0<r=|x-y|\le Aa$. In the proof of \eqref{eq:Gnear}, replace $\dd t$ by $\dd t/\sqrt{\uppi t}$ to obtain
\begin{align}\label{eq:Jnear}
J(x,y)=\frac1{\sqrt\uppi}\int_0^\infty p_t(x,y)\frac{\dd t}{\sqrt t}\asymp_A\begin{cases}1+\log^+\frac ar,&n=1,\\
r^{1-n},&n\ge2.\end{cases}
\end{align}
In particular, we have
\begin{align}\label{eq:Jmax}
m(x)\int_{B(x,Aa)}J(x,y)|f(y)|\,\dd y\lesssim_AMf(x),\qquad m(x)=\frac1{\rho(x)}.
\end{align}
Indeed, summing over dyadic annuli gives the convergent series $C_A\sum_{j\ge0}(1+j)2^{-j}$ in dimension one and $C_A\sum_{j\ge0}2^{-j}$ in higher dimensions.

\begin{proposition}\label{prop:localR}
Assume \eqref{eq:RH} and let $1<p<\infty$. Then \eqref{eq:R} holds if and only if we have \eqref{eq:A}, \eqref{eq:T} and the following estimate.
\begin{align}\label{eq:mJ}
\|mJf\|_{L^p(w)}\lesssim\|f\|_{L^p(w)},\qquad m=\frac1\rho.
\end{align}
Moreover, if $q\ge n$ in \eqref{eq:RH}, then \eqref{eq:A} implies \eqref{eq:T}.
\end{proposition}

\subsection{The kernel near the diagonal}
Fix a ball $B=B(z,\tau a)$, where $a=\rho(z)$, and write $h=h_B$, $b=b_B$. Denote by $K_0$ the kernel of $R_0$.

\begin{lemma}\label{lem:kernel}
Let $f$ be a bounded function supported in $B$. Then for almost every $x\in B$,
\begin{align}\label{eq:localR}
Rf(x)=R_0f(x)+b(x)Jf(x)+\int_BE(x,y)f(y)\,\dd y,
\end{align}
where, for some $\alpha>0$ and all $x,y\in B$ with $x\ne y$,
\begin{align}\label{eq:err}
|E(x,y)|\lesssim_\tau|x-y|^{-n}\left(\frac{|x-y|}a\right)^\alpha.
\end{align}
Moreover, for each fixed $c>0$ and almost every $x\in B$, we have the following estimates whenever $|x-y|\ge ca$.
\begin{align}\label{eq:far}
|\nabla_xJ(x,y)-b(x)J(x,y)|\lesssim_{c,\tau}a^{-1}J(x,y),\quad aJ(x,y)\lesssim_cG(x,y).
\end{align}
\end{lemma}

\begin{proof}
Set $N=n+1$, $X=(x,s)$ and $Y=(y,t)$. Twice the Green function of $-\Delta_X+V(x)$ is given by
\begin{align*}
\mathcal J(X,Y)=2\int_0^\infty p_u(x,y)(4\uppi u)^{-\frac12}\e^{-\frac{(s-t)^2}{4u}}\,\dd u.
\end{align*}
In particular, we obtain
\begin{align}\label{eq:lift}
\mathcal J((x,0),(y,0))=J(x,y),\qquad\int_\R\mathcal J((x,s),(y,0))\,\dd s=2G(x,y).
\end{align}
Note that $\mathcal J(\cdot,Y)$ satisfies $(-\Delta_X+V)\mathcal J=0$ away from $Y$ by \eqref{eq:jointheat} and the argument following \eqref{eq:quotient}. Suppose that $|x-y|\ge ca$. Applying Harnack's inequality and the interior gradient estimate to $\mathcal J/h$ on a ball centered at $(x,0)$ of radius $c'a$ with $c'$ sufficiently small, we obtain the first inequality in \eqref{eq:far}. For the second, we integrate the lower bound from Harnack's inequality over $|s|\le c'a/2$ and use \eqref{eq:lift}. In this case we may take a ball centered at $x$ of radius comparable to $\min\{c,1\}\rho(x)$.

We first establish \eqref{eq:localR} in dimension one. Let $G_s=(L+s^2)^{-1}$ and $G_s^0=(-\Delta+s^2)^{-1}$ for $s>0$. Integrating both sides of \eqref{eq:duhamel} against $\e^{-s^2t}\,\dd t$ and applying Tonelli's theorem, we obtain
\begin{align*}
(G_s^0-G_s)(x,y)=\frac1{2s}\int_\R\e^{-s|x-v|}V(v)G_s(v,y)\,\dd v.
\end{align*}
By symmetry and the identity used in the proof of \eqref{eq:kill}, we have
\begin{align*}
\int_\R V(v)G_s(v,y)\,\dd v=\int_0^\infty\e^{-s^2t}H_tV(y)\,\dd t\le\lim_{T\to\infty}(1-H_T\mathbf1(y))\le1.
\end{align*}
Since the difference quotients of $\e^{-s|x-v|}/(2s)$ with respect to $x$ are bounded by $1/2$, we can differentiate under the integral sign even when $x=y$. Thus
\begin{align*}
|\partial_x(G_s-G_s^0)(x,y)|\le\frac12\int_\R\e^{-s|x-v|}V(v)G_s(v,y)\,\dd v\le\frac12.
\end{align*}
For $s\ge a^{-1}$, we use $G_s(v,y)\le G_s^0(v,y)\le1/(2s)$ and sum over the annuli of radii $2^j/s$. By the doubling property and \eqref{eq:kato}, we have
\begin{align*}
|\partial_x(G_s-G_s^0)(x,y)|\lesssim\frac1s\int_{B(x,\frac1s)}V\lesssim(sa)^{-\delta},\qquad\delta=2-\frac1{q_1}>1.
\end{align*}
Since $(2/\uppi)\int_0^\infty\sqrt\lambda/(\lambda+s^2)\,\dd s=1$ for $\lambda>0$, it follows from the spectral theorem that
\begin{align*}
R=\frac2\uppi\int_0^\infty\partial_xG_s\,\dd s,\qquad R_0=\frac2\uppi\int_0^\infty\partial_xG_s^0\,\dd s
\end{align*}
where the truncated integrals converge strongly on $L^2$. For the difference of the two operators, the kernel integral converges absolutely and uniformly on $B\times B$ since
\begin{align*}
\int_0^\infty\min\{1,(sa)^{-\delta}\}\,\dd s\lesssim a^{-1}.
\end{align*}
Testing the truncated difference against bounded functions supported in $B$ and using Fubini's theorem, we see that $R-R_0$ has a kernel on $B$ bounded by $C/a$. Here $K_0(x-y)=-1/(\uppi(x-y))$ is the kernel of the classical Riesz transform. Subtracting $b(x)J(x,y)$ from the kernel of the difference and using \eqref{eq:Jnear} and $|b|\lesssim_\tau a^{-1}$, we obtain
\begin{align*}
|E(x,y)|\lesssim_\tau\frac1a\left(1+\log\frac a{|x-y|}\right)\lesssim_\alpha\frac1{|x-y|}\left(\frac{|x-y|}a\right)^\alpha
\end{align*}
for each $0<\alpha<1$. This proves \eqref{eq:localR} and \eqref{eq:err} in the case $n=1$.

Now assume $n\ge2$, so that $N=n+1\ge3$. Set $\Phi(Z)=2|Z|^{2-N}/((N-2)|\mathbb S^{N-1}|)$. We claim that for $x,y\in3B$, $0<r=|X-Y|\le a/2$ and $0<\alpha<\delta$,
\begin{align}\label{eq:comparison}
0\le\Phi(X-Y)-\mathcal J(X,Y)\lesssim r^{2-N}\left(\frac ra\right)^\alpha.
\end{align}
Indeed, $x$ and $y$ belong to $B(z,2a)$. Applying the convolution estimate in the proof of Lemma~\ref{lem:heat} at both points, we see that $h_u^0(x-y)-p_u(x,y)$ is bounded by $Cu^{-n/2}(\sqrt u/a)^\delta$ for $0<u\le a^2$. Taking the geometric mean of this estimate and the free heat kernel bound with exponents $\alpha/\delta$ and $1-\alpha/\delta$, respectively, we obtain
\begin{align*}
\Phi(X-Y)-\mathcal J(X,Y)\lesssim a^{-\alpha}\int_0^\infty u^{-\frac{N-\alpha}2}\e^{-\frac{cr^2}u}\,\dd u\lesssim a^{-\alpha}r^{2-N+\alpha}.
\end{align*}
For $u>a^2$ we have used only the free heat kernel bound. The last integral converges at infinity since $\alpha<\delta<1\le N-2$.

Extend $h$ to be independent of the last variable. By \eqref{eq:quotient}, $\mathcal J(\cdot,Y)/h$ satisfies an equation in divergence form away from $Y$. For $x,y\in B$ and $0<r\le\tau a/4$, set
\begin{align*}
U=\frac{\mathcal J(\cdot,Y)}h-\frac{\Phi(\cdot-Y)}{h(x)}\quad\text{in }B(X,\frac r4).
\end{align*}
Since the denominator in the second term is constant and $\Phi$ is harmonic in this ball, we have
\begin{align*}
\operatorname{div}(h^2\nabla U)=-\operatorname{div}\left(\frac{h^2-h(x)^2}{h(x)}\nabla\Phi(\cdot-Y)\right).
\end{align*}
After the change of variables $Z=X+r\xi$, the norm of $r^{N-2}U(Z)$ in $L^\infty$ and that of
\begin{align*}
r^{N-1}\frac{h(Z)^2-h(x)^2}{h(x)}\nabla\Phi(Z-Y)
\end{align*}
in $C^\alpha(B(0,1/4))$ are both $O_\tau((r/a)^\alpha)$ by \eqref{eq:hreg} and \eqref{eq:comparison}. It follows from the interior Schauder estimate that
\begin{align*}
|\nabla U(X)|\lesssim_\tau r^{1-N}\left(\frac ra\right)^\alpha.
\end{align*}
The quotient has a $C^{1,\alpha}$ representative. On $s=t=0$, write $J=h(\mathcal J/h)$ and take the weak derivative with respect to $x$. Since $h(X)\nabla U(X)=h(X)\nabla(\mathcal J/h)(X)-\nabla\Phi(X-Y)$, the first $n$ components of this identity give
\begin{align*}
\nabla_xJ(x,y)=K_0(x-y)+b(x)J(x,y)+E(x,y)
\end{align*}
where $E$ satisfies the required estimate.

When $|x-y|\ge\tau a/4$ and both points belong to $B$, we obtain the same estimate by \eqref{eq:far}, \eqref{eq:Jnear} and the bound for $K_0$.

Let $f$ be bounded and compactly supported, and define $I_1f$ by convolution with $\Phi((\cdot,0))$. Note that in dimension two, $I_1f$ need not belong to $L^2$. For every $n\ge2$, we have
\begin{align*}
\frac1{\sqrt\uppi}\int_\varepsilon^T\e^{u\Delta}f\,\frac{\dd u}{\sqrt u}\longrightarrow I_1f\quad\text{in }L^1_{\mathrm{loc}},\qquad\nabla I_1f=R_0f\quad\text{in distributions}.
\end{align*}
Indeed, $I_1|f|$ dominates the integrals, and their gradients converge in $L^2$ to $R_0f$ as $\varepsilon\downarrow0$ and $T\to\infty$.

Now fix $y\in B$. To compute the distributional derivative of $J(\cdot,y)-\Phi((\cdot-y,0))$, take $\psi\in C_c^\infty(B)$ and integrate by parts outside $B(y,\varepsilon)$. By \eqref{eq:comparison}, the boundary term is bounded by
\begin{align*}
C\|\psi\|_\infty\varepsilon^{n-1}\varepsilon^{2-N}\left(\frac\varepsilon a\right)^\alpha=C\|\psi\|_\infty\left(\frac\varepsilon a\right)^\alpha.
\end{align*}
Since $t_0>n$, we can use \eqref{eq:hreg} and \eqref{eq:Jnear} to obtain $\int_B|b(x)|J(x,y)\,\dd x\lesssim_\tau1$ by H\"older's inequality, uniformly in $y$. Also, $\int_B|E(x,y)|\,\dd x\lesssim_\tau1$ by \eqref{eq:err}. Let $\varepsilon\downarrow0$ and integrate against $f(y)$ to get \eqref{eq:localR}.
\end{proof}

\subsection{Proof of Proposition~\ref{prop:localR}}
\begin{proof}
Suppose that \eqref{eq:R} holds. We first prove \eqref{eq:A}. Let $B,z,a,b$ be as in Lemma~\ref{lem:kernel} and set
\begin{align*}
D=B(z,r),\qquad D_\pm=D\pm4re_1,\qquad E_\pm=\{x\in D_\pm:r|b(x)|\le c_0\}.
\end{align*}
Choose $r/a$ small enough that all three balls lie in $B$. For one point in $D$ and the other in either translate, we have $|K_{0,1}(x-y)|\gtrsim r^{-n}$ and $|E(x,y)|\lesssim_\tau r^{-n}(r/a)^\alpha$. Fix $c_0>0$ sufficiently small and then decrease $r/a$. If $n\ge2$, then for $x\in E_\pm$ and $y\in D$ it follows from \eqref{eq:Jnear} that
\begin{align*}
|E(x,y)|+|b(x)|J(x,y)\le\frac12|K_{0,1}(x-y)|.
\end{align*}
In dimension one, the above estimate holds on the whole of $D_\pm$, since $|b|J\lesssim_\tau a^{-1}(1+\log(a/r))=o(r^{-1})$ as $r/a\to0$. Moreover, $r\|b\|_\infty\le C_\tau r/a\le c_0$, so that $E_\pm=D_\pm$. When $n\ge2$, by \eqref{eq:hreg} we have
\begin{align*}
\frac{|D_\pm\setminus E_\pm|}{|D|}\le C_\tau c_0^{-t_0}\left(\frac ra\right)^{t_0-n}\le\frac12.
\end{align*}
Thus the first component of the kernel has a constant sign on each of the sets $E_\pm\times D$. As before, we take $f=\min\{\sigma,k\}\mathbf1_D$, divide by $\int_Df$ and let $k\to\infty$ to obtain
\begin{align}\label{eq:twotrans}
w(E_\pm)\sigma(D)^{p-1}\lesssim|D|^p.
\end{align}

To estimate the mass of $D$, we now test in the opposite direction. If $x\in D$ and $b_1(x)\ge0$, then for $y\in E_+$ we have
\begin{align*}
K_{0,1}(x-y)+b_1(x)J(x,y)\ge c_n\frac{y_1-x_1}{|x-y|^{n+1}}\gtrsim r^{-n}.
\end{align*}
Since the absolute value of $E(x,y)$ is less than half the first term, we have $|R\mathbf1_{E_+}|\gtrsim1$ on $D\cap\{b_1\ge0\}$. On $D\cap\{b_1<0\}$ we use $\mathbf1_{E_-}$, in which case the sign is reversed. By \eqref{eq:R} and \eqref{eq:twotrans}, we obtain
\begin{align*}
w(D)\lesssim w(E_+)+w(E_-)\lesssim|D|^p\sigma(D)^{1-p}.
\end{align*}
Thus \eqref{eq:A} follows from the comparison of balls in Section~\ref{sec:pre}.

We next prove \eqref{eq:mJ}. Let $D=B(z,a)$, where $a=\rho(z)$, and take $f\ge0$ bounded and compactly supported. Write $f_0=f\mathbf1_{4D}$ and $u=J(f-f_0)$. Note that in $3D$ we have $\Delta u\ge Vu\ge0$. Indeed, by \eqref{eq:form} we may test $Lu$ against $0\le\psi\in C_c^\infty(3D)$ to obtain
\begin{align*}
\langle Lu,\psi\rangle=\langle f-f_0,L^{\frac12}\psi\rangle=-\frac1{2\sqrt\uppi}\int_0^\infty\langle H_t(f-f_0),\psi\rangle\,\frac{\dd t}{t^{\frac32}}\le0.
\end{align*}
Here we have used the formula for the square root in terms of $I-H_t$ and the disjointness of the supports. The integral converges at zero by the Gaussian bound. Taking a cutoff function equal to one on $2D$ as a test function, we obtain
\begin{align*}
\int_{2D}Vu\lesssim a^{-1}\int_{3D}|\nabla u|.
\end{align*}
By \eqref{eq:mass} and H\"older's inequality, the set $E=\{x\in D:V(x)\ge\frac12\avg VD\}$ satisfies $|E|\gtrsim|D|$. Since $\avg VD\asymp a^{-2}$, the submean inequality and Poincar\'e's inequality yield
\begin{align*}
\sup_Du\lesssim\avg u{2D}\lesssim\avg uE+a\avg{|\nabla u|}{2D}\lesssim a\avg{|\nabla u|}{3D}.
\end{align*}
On $D$ we have $mJf_0\lesssim Mf_0$ by \eqref{eq:Jmax} and \eqref{eq:rho}. Using \eqref{eq:A}, the identity $\nabla u=Rf-Rf_0$, \eqref{eq:localop} and \eqref{eq:R}, we obtain
\begin{align*}
\int_D|mJf|^pw&\lesssim\int_{3D}(|Rf|^p+|Rf_0|^p)w+\int_D|Mf_0|^pw\\
&\lesssim\int_{3D}|Rf|^pw+\int_{4D}|f|^pw.
\end{align*}
Summing over $D=B(z_i,\rho(z_i))$ and using bounded overlap and \eqref{eq:R}, we obtain \eqref{eq:mJ}.

It remains to verify \eqref{eq:T}. Take $f$ supported in $B$. Summing over dyadic annuli, we see that the error integral in \eqref{eq:localR} is bounded in absolute value by $C_\tau Mf$. Hence by \eqref{eq:R} and \eqref{eq:localop} we have
\begin{align*}
\|bJf\|_{L^p(B,w)}\lesssim\|f\|_{L^p(B,w)}.
\end{align*}
For $\varphi\in C_c^\infty(B)$, integrate the directional derivative along each ray starting at $x\in B$ and then take the average over all directions. By \eqref{eq:Jnear}, we obtain
\begin{align}\label{eq:sob}
|\varphi(x)|\lesssim\int_B|x-y|^{1-n}|\nabla\varphi(y)|\,\dd y\lesssim J(|\nabla\varphi|)(x).
\end{align}
Combining the last two estimates, we obtain \eqref{eq:T}. If $q\ge n$ in \eqref{eq:RH}, we use $|b|\lesssim_\tau a^{-1}$ and $|\varphi|\lesssim aM(|\nabla\varphi|)$ in \eqref{eq:sob} to deduce \eqref{eq:T} from \eqref{eq:A} alone.

Conversely, assume that \eqref{eq:A}, \eqref{eq:T} and \eqref{eq:mJ} hold. Take a ball $B=B_i$ from the covering and write $f=f_1+f_2$, where $f_1=f\mathbf1_{\frac12B}$. Choose $\chi\in C_c^\infty(B)$ equal to one on $\frac12B$ with $|\nabla\chi|\lesssim_\tau a^{-1}$. For $x\in\frac14B$, we use \eqref{eq:localR} and \eqref{eq:localop} to reduce the estimate for $Rf_1$ to that for $bJf_1$. When $n=1$, it follows from \eqref{eq:Jmax} and $|b|\lesssim_\tau a^{-1}$ that $|bJf_1|\lesssim_\tau Mf_1$. For $n\ge2$, set $F=I_1(|f_1|)$. Since $J|f_1|\le F$, $\nabla F=R_0(|f_1|)$ and $F/a\lesssim Mf_1$ on $B$, we have
\begin{align*}
\int_{\frac14B}|bJf_1|^pw&\le\int_B|b\chi F|^pw\lesssim\int_B|\nabla(\chi F)|^pw\\
&\lesssim\int_B\big(|R_0(|f_1|)|^p+|Mf_1|^p\big)w\lesssim\int_{\frac12B}|f|^pw.
\end{align*}
To justify the application of \eqref{eq:T}, first approximate $|f_1|$ by smooth nonnegative functions supported in $\frac34B$, with convergence in $L^p(B,w)$ and almost everywhere. Then apply Fatou's lemma to the positive potentials.

Now let $u=J|f_2|$. By \eqref{eq:far}, $|Rf_2|\lesssim_\tau(a^{-1}+|b|)u$ on $\frac14B$. Applying Harnack's inequality in one more dimension to $\mathcal J(\cdot,(y,0))/h$ for $y\notin\frac12B$, we obtain $\sup_{\frac14B}u\lesssim\inf_{\frac14B}u$. It follows from \eqref{eq:T} with $\varphi=\chi$ that
\begin{align*}
\int_{\frac14B}|b|^pw\lesssim a^{-p}w(B)\lesssim a^{-p}w(\frac14B).
\end{align*}
Consequently,
\begin{align*}
\int_{\frac14B}|Rf_2|^pw\lesssim\int_{\frac14B}|mJ(|f|)|^pw.
\end{align*}
Summing over $i$ and using \eqref{eq:mJ}, we obtain \eqref{eq:R}. This completes the proof.
\end{proof}

\subsection{An equivalent form of the trace inequality}
For any compact set $E\subset B$, define
\begin{align*}
\operatorname{Cap}_{p,w}(E;B)=\inf\left\{\int_B|\nabla\varphi|^pw:\varphi\in C_c^\infty(B),\ \varphi\ge1\text{ near }E\right\}.
\end{align*}
We show that \eqref{eq:T} is equivalent to the following inequality.
\begin{align*}
\int_E|b_B|^pw\lesssim\operatorname{Cap}_{p,w}(E;B).
\end{align*}
Taking the infimum over the admissible functions gives one direction. Conversely, let $E_j=\{|\varphi|\ge2^j\}$ and take a smooth cutoff function of $|\varphi|$ which vanishes below $2^{j-1}$, equals one in a neighborhood of $E_j$ and has derivative bounded by $C2^{-j}$. Then
\begin{align*}
2^{jp}\int_{E_j}|b_B|^pw\lesssim\int_{\{2^{j-1}<|\varphi|<2^j\}}|\nabla\varphi|^pw.
\end{align*}
Summing over $j\in\mathbb Z$, we obtain \eqref{eq:T}.

\section{The global condition for the Riesz transform}\label{sec:poisson}

We now prove the following result concerning the positive operator in Proposition~\ref{prop:localR}.

\begin{proposition}\label{prop:globalR}
Suppose that \eqref{eq:RH} and \eqref{eq:A} hold. Then \eqref{eq:mJ} holds if and only if \eqref{eq:G} holds.
\end{proposition}

We first prove sufficiency. Split the kernel at $|x-y|=\tau\rho(x)$. On the smaller ball we use \eqref{eq:Jmax} and the local maximal estimate. On the complement we apply \eqref{eq:far} with a ball centered at $x$ and then use Lemma~\ref{lem:tails}. For necessity, we first decompose the Green operator on balls.

\subsection{Poisson and Green operators on balls}
Fix a sufficiently small $\lambda>0$. For $s\ge0$ and a ball $D$, let $P_s^D$ be the operator which assigns to the boundary data the solution of $(L+s^2)u=0$ in $D$. Denote by $Q_s^D$ the corresponding Green operator with zero boundary values. For $a=\rho(x)$, we define
\begin{align*}
P_sf(x)&=\frac1{\lambda a}\int_{\lambda a}^{2\lambda a}P_s^{B(x,r)}(f|_{\partial B(x,r)})(x)\,\dd r,\\
Q_sf(x)&=\frac1{\lambda a}\int_{\lambda a}^{2\lambda a}Q_s^{B(x,r)}f(x)\,\dd r.
\end{align*}
Write $P=P_0$, $Q=Q_0$ and $G_s=(L+s^2)^{-1}$ for $s>0$, and set $G_0=G$. We understand the inequalities between positive operators below to hold on nonnegative functions.

\begin{lemma}\label{lem:P}
Let $A_x=\{y:\lambda a<|x-y|<2\lambda a\}$, where $a=\rho(x)$. Then there exist constants $q_0<1$ and $c_*>0$ such that
\begin{align}
P(x,y)&\asymp_\lambda a^{-n}\mathbf1_{A_x}(y),\qquad P\mathbf1(x)\le q_0,\label{eq:Pbound}\\
P_s(x,\cdot)&\ge(1-Cs^2a^2)_+P(x,\cdot),\label{eq:Ps}\\
(P_sQ_s)(x,\cdot)&\ge c_\lambda a^2P(x,\cdot)\quad\text{if }sa\le c_*.\label{eq:PQ}
\end{align}
Moreover, we have
\begin{align}\label{eq:split}
G_s=Q_s+P_sG_s,\qquad G_s\ge\sum_{j=0}^kP_s^jQ_s,\qquad G=\sum_{j=0}^\infty P^jQ.
\end{align}
\end{lemma}

\begin{proof}
Let $D=B(x,r)$, where $\lambda a\le r\le2\lambda a$. Denote by $D_s$ and $\Pi_s$ the Dirichlet Green and Poisson kernels of $-\Delta+s^2$ in $D$, respectively. In dimension one we take counting measure on the boundary. The maximum principle implies that $0\le D_s\le D_0$ and $0\le\Pi_s\le\Pi_0$. By \eqref{eq:kato}, we have
\begin{align*}
\|D_sV\|_{\infty\to\infty}\le C\sup_{u\in D}\int_D\kappa_{2r}(|u-v|)V(v)\,\dd v\le C\lambda^\delta<\frac12.
\end{align*}
Here $D_sV$ denotes the composition of the Green operator with multiplication by $V$. Thus for bounded right-hand sides and continuous boundary data we may write
\begin{align*}
Q_s^D=\sum_{j\ge0}(-D_sV)^jD_s,\qquad P_s^D=\sum_{j\ge0}(-D_sV)^j\Pi_s.
\end{align*}
Indeed, $D_s(Vu)$ is continuous up to the boundary and vanishes there for every bounded $u$ by the Dirichlet $W^{2,q_1}$ estimate, since $q_1>n/2$. The two series solve the corresponding equations, and by the maximum principle we have $0\le Q_s^D\le D_s$ and $0\le P_s^D\le\Pi_s$. The same norm bound gives absolute convergence of the kernel series at each interior point in $L^1(D)$ and $L^1(\partial D)$, respectively. Scaling the free kernels to the unit ball, we see that the kernels are measurable in $x,r,s$. The following estimates hold for each center and almost every input point.

We first show that for $\zeta\in\partial D$,
\begin{align*}
D_0(x,z)\frac{\Pi_0(z,\zeta)}{\Pi_0(x,\zeta)}\lesssim\kappa_r(|x-z|)+\kappa_r(|z-\zeta|).
\end{align*}
On the inner half-ball, the ratio of the Poisson kernels is bounded. On the outer annulus, we have $D_0(x,z)\lesssim r^{1-n}(r-|x-z|)$ and $\Pi_0(z,\zeta)/\Pi_0(x,\zeta)\lesssim r^{n-1}(r-|x-z|)/|z-\zeta|^n$. Hence the left-hand side is at most $C|z-\zeta|^{2-n}$ there. In dimension one the same estimates follow from $D_0(x,z)=(r-|x-z|)/2$ and the affine Poisson kernels. By the identity $\Pi_0-P_0^D=D_0VP_0^D$ and the bound $P_0^D\le\Pi_0$, we may apply \eqref{eq:kato} on the balls $B(x,2r)$ and $B(\zeta,2r)$ to obtain, for almost every $\zeta$,
\begin{align*}
0\le\Pi_0(x,\zeta)-P_0^D(x,\zeta)\le C\lambda^\delta\Pi_0(x,\zeta)\le\frac12\Pi_0(x,\zeta).
\end{align*}
Moreover, $0\le P_0^D-P_s^D=s^2Q_0^DP_s^D\le s^2D_0\Pi_0$. Integrating the preceding kernel estimate with $V$ replaced by $1$, we see that the difference at $x$ is at most $Cs^2a^2P_0^D(x,\zeta)$. Since $\Pi_0(x,\zeta)=|\partial D|^{-1}$, averaging in $r$ gives the kernel estimate in \eqref{eq:Pbound} and the inequality in \eqref{eq:Ps}.

We next prove that if $sa\le1$ and $0<|x-y|\le\lambda a/2$, then
\begin{align}\label{eq:Qnear}
Q_s(x,y)\gtrsim\kappa_{\lambda a}(|x-y|).
\end{align}
Indeed, $D_0(x,y)\asymp\kappa_r(|x-y|)$ for $0<|x-y|\le r/2$. In dimension two this follows from $D_0(x,y)=(2\uppi)^{-1}\log(r/|x-y|)$. We also have $0\le D_0-Q_s^D\le D_0(V+s^2)D_0$. Since at least one of the distances $|x-z|,|z-y|$ is at least $|x-y|/2$ and $\kappa_r(t/2)\lesssim\kappa_r(t)$, we obtain
\begin{align*}
\frac{D_0(x,z)D_0(z,y)}{D_0(x,y)}\lesssim\kappa_r(|x-z|)+\kappa_r(|z-y|).
\end{align*}
The bound $C(\lambda^\delta+s^2r^2)$ for the relative error follows from \eqref{eq:kato}. Taking $\lambda$ sufficiently small and averaging in $r$, we obtain \eqref{eq:Qnear}.

Since $V\in L^{q_1}(D)$ and $Q_0^D\le D_0$, we obtain the solution with zero boundary values and right-hand side $V$ by letting $j\to\infty$ in $Q_0^D(V\wedge j)$. For instance, the error is bounded uniformly by $\|D_0((V-j)_+)\|_\infty\lesssim_D\|(V-j)_+\|_{L^{q_1}(D)}$. Applying this observation to $1-P_0^D\mathbf1$ and averaging over the radii, we have
\begin{align*}
1-P\mathbf1(x)=QV(x)\gtrsim_\lambda a^{2-n}\int_{B(x,\frac{\lambda a}2)}V\gtrsim_\lambda1.
\end{align*}
This proves the remaining estimate in \eqref{eq:Pbound}. For $y\in A_x$, the set $A_x\cap B(y,c\lambda a)$ has volume $\gtrsim_\lambda a^n$ for a sufficiently small fixed $c$. On this set we have $\rho(z)\asymp a$. Choose first $c$ and then $c_*$ so small that $|z-y|\le\lambda\rho(z)/2$, $s\rho(z)\le1$ and $Cs^2a^2\le1/2$ whenever $sa\le c_*$. By \eqref{eq:Ps} and \eqref{eq:Qnear}, the integral of $P_s(x,z)Q_s(z,y)$ over this set is $\gtrsim_\lambda a^{2-n}$. This proves \eqref{eq:PQ}.

Finally, let $f$ be bounded and compactly supported. For $s\ge0$, $G_sf=\int_0^\infty\e^{-s^2t}H_tf\,\dd t$ is continuous by \eqref{eq:jointheat} and the estimate $|H_tf|\le\|f\|_\infty$. Note that $(L+s^2)G_sf=f$ holds in the weak sense also when $s=0$. Indeed, $G_sf\to Gf$ locally uniformly as $s\downarrow0$. Testing with $\chi^2G_sf$ for a cutoff function $\chi$ gives a uniform local $W^{1,2}$ bound. Now write $G_sf$ in $D$ as the sum of the solution with zero boundary values and the solution of the homogeneous equation with boundary values $G_sf$. Evaluating at $x$ and averaging in $r$, we obtain $G_s=Q_s+P_sG_s$. Iterating this identity gives the inequality in \eqref{eq:split}. Since $G|f|$ is bounded by \eqref{eq:Gnear} and \eqref{eq:Gaway}, we have $\|P^{k+1}G|f|\|_\infty\le q_0^{k+1}\|G|f|\|_\infty$. This proves the last identity for bounded functions with compact support. The general case follows by monotone convergence.
\end{proof}

\subsection{From decay of the powers of \texorpdfstring{$P$}{P} to \texorpdfstring{\eqref{eq:G}}{(G)}}
We shall apply the operators of Lemma~\ref{lem:P} with two different weights.

\begin{lemma}\label{lem:pexp}
Suppose that \eqref{eq:A} holds and let $v=W$ or $v=m^pw$. If
\begin{align*}
\|P^j\|_{L^p(v)\to L^p(v)}\lesssim\e^{-\nu j},\qquad j\ge0,
\end{align*}
for some $\nu>0$, then \eqref{eq:G} holds.
\end{lemma}

\begin{proof}
Note that $v$ satisfies the local $A_p$ condition by \eqref{eq:rho} and \eqref{eq:localcomp}. The kernel of $Q$ is supported on $|x-y|\le2\lambda\rho(x)$ and is bounded by $C\kappa_{2\lambda\rho(x)}(|x-y|)$. Summation over dyadic annuli gives
\begin{align*}
Q(m^2|f|)(x)\lesssim\sup_{0<r\le2\lambda\rho(x)}\avg{|f|}{B(x,r)}.
\end{align*}
The right-hand side is bounded in $L^p(v)$ by \eqref{eq:localop} and the covering argument. By \eqref{eq:d}, the kernel of $P^jQ$ vanishes unless $d(x,y)\le C_0(j+1)$. Take $0<\varepsilon<\nu/C_0$. Then for $f\ge0$ we have
\begin{align*}
\int_{\R^n}\e^{\varepsilon d(x,y)}G(x,y)m(y)^2f(y)\,\dd y\le\sum_{j\ge0}\e^{\varepsilon C_0(j+1)}P^jQ(m^2f)(x)
\end{align*}
by \eqref{eq:split}. Hence the operator on the left-hand side is bounded on $L^p(v)$.

Now suppose that $d(x,y)$ is sufficiently large. Let $a=\rho(x)$, $b=\rho(y)$, $D_x=B(x,\tau a)$ and $D_y=B(y,\tau b)$. Set $\kappa=0$ if $v=W$ and $\kappa=1$ if $v=m^pw$. By \eqref{eq:localcomp}, we have $v(D_x)\asymp a^{n-p\kappa}W(x)$. Applying the above operator to $\mathbf1_{D_y}$ and using \eqref{eq:Glocal} on $D_x\times D_y$, we obtain
\begin{align*}
\e^{\varepsilon d(x,y)}G(x,y)b^{n-2}\left(\frac ab\right)^{\frac np-\kappa}\left(\frac{W(x)}{W(y)}\right)^{\frac1p}\lesssim1.
\end{align*}
By \eqref{eq:d}, we may replace $b^{n-2}$ by $|x-y|^{n-2}$ and omit the factor involving $a/b$ at the expense of a fixed power of $1+d(x,y)$. By \eqref{eq:heatgreen}, we may similarly replace $|x-y|^{n-2}G(x,y)$ by $\mathcal H_V(x,y)$. These powers can be absorbed into $\e^{\varepsilon d(x,y)/2}$. For bounded $d(x,y)$, we use \eqref{eq:localcomp}. Thus we obtain \eqref{eq:exp}, which implies \eqref{eq:G}.
\end{proof}

\subsection{Proof of Proposition~\ref{prop:globalR}}
\begin{proof}
It remains to prove necessity. Assume that \eqref{eq:mJ} holds. Since multiplication by $m$ is an isometry from $L^p(m^pw)$ onto $L^p(w)$, conjugating $mJ$ by this isometry shows that $S=Jm$ is bounded on $L^p(m^pw)$. For $x_0=x$, set $a_i=\rho(x_i)$, $A_j=(\sum_{i=0}^{j-1}a_i^2)^{1/2}$ and
\begin{align*}
\dd\uppi_j=P(x_0,x_1)\cdots P(x_{j-1},x_j)\,\dd x_1\cdots\dd x_j.
\end{align*}
We first show that for $f\ge0$,
\begin{align}\label{eq:S}
Sf(x)\ge c\sum_{j\ge1}\int\frac{a_{j-1}}{A_j}f(x_j)\,\dd\uppi_j.
\end{align}
Indeed, applying Tonelli's theorem to the heat kernel representation and integrating first in $s$, we obtain the identity below. The inequality follows from \eqref{eq:split}.
\begin{align*}
J=\frac2\uppi\int_0^\infty G_s\,\dd s,\qquad G_s\ge\sum_{j=1}^kP_s^{j-1}(P_sQ_s).
\end{align*}
Here we used $\int_0^\infty\e^{-s^2t}\,\dd s=\sqrt\uppi/(2\sqrt t)$. In the $j$th term we apply \eqref{eq:Ps} to the first $j-1$ factors and \eqref{eq:PQ} to the last one. By positivity we may restrict the integration in $s$ to $0<s<c'/A_j$ along each path. If $c'$ is sufficiently small, then $sa_{j-1}\le c_*$ and
\begin{align*}
\prod_{i=0}^{j-2}(1-Cs^2a_i^2)_+\ge1-Cs^2A_j^2\ge\frac12.
\end{align*}
Since consecutive radii are comparable, the last factor together with $m(x_j)$ contributes $c_\lambda a_{j-1}^2/a_j\gtrsim a_{j-1}$. Integrating in $s$ and then passing to the limit in $k$, we obtain \eqref{eq:S}.

Now take any $M$ consecutive steps, number them starting from zero and set
\begin{align*}
H=\sum_{i=0}^{M-1}a_i,\qquad a_*=\min_{i<M}a_i,\qquad a^*=\max_{i<M}a_i.
\end{align*}
By \eqref{eq:Pbound}, each point lies within a distance $2\lambda H$ of a point where the minimum is attained. It follows from \eqref{eq:rho} that $a^*\lesssim a_*(1+2\lambda H/a_*)^\gamma$. Since $H/a_*\ge M$, we have
\begin{align}\label{eq:gain}
\sum_{j=1}^M\frac{a_{j-1}}{A_j}\ge\frac H{(\sum_{i<M}a_i^2)^{\frac12}}\ge\sqrt{\frac H{a^*}}\gtrsim M^{\frac{1-\gamma}2}.
\end{align}

Choose $\xi>0$ such that $\xi\|S\|<1$. Then $U=\sum_{l\ge0}\xi^lS^l$ is bounded on $L^p(m^pw)$. Applying \eqref{eq:S} to each factor of $S^l$ amounts to dividing a path of $N$ steps into $l$ nonempty consecutive pieces. Let $Z_N$ denote the sum of the coefficients over all divisions of the path. Grouping the terms according to the length of the first piece gives $Z_0=1$ and
\begin{align*}
Z_N(x_0,\ldots,x_N)=c\xi\sum_{j=1}^N\frac{a_{j-1}}{A_j}Z_{N-j}(x_j,\ldots,x_N).
\end{align*}
By \eqref{eq:gain}, we may choose $M$ so large that the first $M$ coefficients sum to at least two on every path of length at least $M$. If $N<M$, dividing the path into single steps gives $Z_N\ge(c\xi)^N$. For $N\ge M$, we obtain by induction
\begin{align*}
Z_N\ge c\xi\sum_{j=1}^M\frac{a_{j-1}}{A_j}c_M2^{\frac{N-j}M}\ge c_M2^{\frac NM}
\end{align*}
where $c_M=\min_{0\le j<M}(c\xi)^j2^{-j/M}$. Since all the terms are nonnegative, we may apply Tonelli's theorem to obtain
\begin{align*}
Uf(x)\ge\sum_{N\ge0}\int Z_Nf(x_N)\,\dd\uppi_N\ge c_M\sum_{N\ge0}2^{\frac NM}P^Nf(x)
\end{align*}
where the term corresponding to the path of length zero is $f(x)$. Hence the powers of $P$ satisfy the hypothesis of Lemma~\ref{lem:pexp} with $v=m^pw$ and $\nu=(\log2)/M$. This proves \eqref{eq:G}.
\end{proof}

\begin{proof}[Proof of Theorem~\ref{thm:rough} and Theorem~\ref{thm:main}\,\textup{(ii)}]
Combining Propositions~\ref{prop:localR} and~\ref{prop:globalR}, we obtain the desired characterizations. The implication from \eqref{eq:R} to \eqref{eq:H} follows from Proposition~\ref{prop:heatgeneral}.
\end{proof}

\begin{proof}[Proof of Corollary~\ref{cor:power}]
We first show that \eqref{eq:A} implies the following estimate. There exists $\varepsilon_0>0$ such that for every $B=B(x,r)$ with $r\le\rho(x)$,
\begin{align}\label{eq:localRH}
\avg{v^{1+\varepsilon}}B^{\frac1{1+\varepsilon}}\lesssim\avg vB,\qquad v=w,\sigma,\quad0<\varepsilon\le\varepsilon_0.
\end{align}
Enclose $B$ in a cube $Q$ of comparable size. By Section~\ref{sec:pre}, $w$ satisfies a uniform $A_p$ bound on all subcubes of $Q$ and $\sigma$ satisfies the corresponding $A_{p^\prime}$ bound. We use \eqref{eq:subset} with the appropriate exponent in each case. Let $Q'$ run over the maximal dyadic subcubes of $Q$ on which the average of $v$ exceeds $2\avg vQ$. Their union has measure at most $|Q|/2$. Applying \eqref{eq:subset} to the complement of this union, we obtain $\sum_{Q'}v(Q')\le(1-c)v(Q)$ for some $c>0$. By maximality, $\avg v{Q'}\le2^{n+1}\avg vQ$. Repeat the argument on each $Q'$. Outside the cubes of the next generation, $v$ is bounded almost everywhere by twice its average on the current cube. Thus
\begin{align*}
\int_Qv^{1+\varepsilon}\le(2\avg vQ)^\varepsilon v(Q)\sum_{j\ge0}\big(2^{(n+1)\varepsilon}(1-c)\big)^j.
\end{align*}
Taking $\varepsilon_0$ sufficiently small and using $v(Q)\lesssim v(B)$, we obtain the desired estimate.

Suppose that \textup{(i)} holds with exponent $\theta$. Choose $s<p$ so close to $p$ that $(p-1)/(s-1)<1+\varepsilon_0$ and $p\theta<s$. Since $w^{-1/(s-1)}=\sigma^{(p-1)/(s-1)}$, it follows from \eqref{eq:localRH} that \eqref{eq:A} holds at $s$. Raising \eqref{eq:G} to the power $p/s$, we obtain \eqref{eq:G} at $s$ with exponent $p\theta/s<1$. Hence \textup{(ii)} follows from Proposition~\ref{prop:heatgeneral}. Similarly, if $1<b\le1+\varepsilon_0$ and $b\theta<1$, then $w^b$ satisfies \eqref{eq:A} and $\avg{w^b}{B_x}\asymp W(x)^b$. Raising \eqref{eq:G} to the power $b$ gives \textup{(iii)}.

Conversely, \textup{(ii)} implies \eqref{eq:A} at $s$ and hence at $p$ by H\"older's inequality. Apply \eqref{eq:nonsharp} at $s$ with $0<\eta<p/s-1$ in place of $\varepsilon$. Raising the resulting estimate to the power $s/p$ gives \eqref{eq:G} with $\theta=(1+\eta)s/p$. Now assume \textup{(iii)} and set $b=1+\varepsilon$. Since $w^b$ satisfies \eqref{eq:A}, Jensen's inequality gives, on each of the same balls,
\begin{align*}
\avg wB^b\le\avg{w^b}B\lesssim\avg{\sigma^b}B^{1-p}\le\avg\sigma B^{b(1-p)}\le\avg wB^b.
\end{align*}
Hence \eqref{eq:A} holds for $w$. Applying the above inequalities on each critical ball gives the same comparison of averages as before. Applying \eqref{eq:nonsharp} to $w^b$ with $0<\eta<b-1$ and taking the $b$th root, we obtain \eqref{eq:G} with $\theta=(1+\eta)/b$.

We next consider \textup{(iv)}. Suppose that \textup{(i)} holds and choose
\begin{align*}
\frac1p<\beta<\min\left\{1,\frac1{p-1},\frac1{p\theta}\right\}.
\end{align*}
Let $v=w^\beta$ or $w^{-\beta}$ and take $b=\beta$ or $-\beta$, respectively. For every ball $D=B(x,r)$ with $r\le A\rho(x)$, we have
\begin{align}\label{eq:twoavg}
\avg vD\asymp_A\avg wD^b.
\end{align}
Indeed, by H\"older's inequality, $\avg{w^\beta}D$ and $\avg{w^{-\beta}}D$ are bounded above by $\avg wD^\beta$ and $\avg\sigma D^{(p-1)\beta}$, respectively. The estimate then follows from \eqref{eq:A} and the inequality $1\le\avg vD\avg{v^{-1}}D$.

Let $a=\rho(x)$ and $D_t=B(x,\min\{\sqrt t,a\})$. By the Gaussian estimate, we have
\begin{align*}
H_t(v\mathbf1_{B_x})(x)\lesssim\avg v{D_t}.
\end{align*}
For $t<a^2$, we sum over the dyadic annuli centered at $x$ and use $v(2D)\lesssim v(D)$, which follows on these scales from \eqref{eq:twoavg}. For $t\ge a^2$ the estimate follows directly. Now choose $0<\eta<1-p\theta\beta$. If $y\notin B_x$, by \eqref{eq:heatsup} and the Gaussian estimate we obtain
\begin{align*}
p_t(x,y)&\lesssim t^{-\frac n2}\e^{-\frac{\eta|x-y|^2}{4t}}\mathcal H_V(x,y)^{1-\eta}\\
&\lesssim_\eta a^{-n}\e^{-\frac{\eta a^2}{8t}}\mathcal H_V(x,y)^{1-\eta}.
\end{align*}
Applying \eqref{eq:G} in both orders of $x,y$ and using \eqref{eq:shen}, we have
\begin{align*}
\mathcal H_V(x,y)^{1-\eta}W(y)^b\lesssim\mathcal H_V(x,y)^{1-\eta-p\theta\beta}W(x)^b\lesssim\e^{-cd(x,y)}W(x)^b.
\end{align*}
Set $d_j=d(x,z_j)$. For $y\in B_j$ we have $W(y)\asymp W(z_j)$ and $|d(x,y)-d_j|\lesssim1$. Thus by \eqref{eq:twoavg} and \eqref{eq:d},
\begin{align*}
\int_{B_j\setminus B_x}p_t(x,y)v(y)\,\dd y\lesssim\e^{-\frac{\eta a^2}{8t}}(1+d_j)^D\e^{-cd_j}W(x)^b.
\end{align*}
Summing over $j$ and using \eqref{eq:pack}, we obtain
\begin{align*}
H_tv(x)\lesssim\avg v{D_t}+\e^{-\frac{c\eta a^2}t}\avg v{B_x}\lesssim\avg v{D_t},
\end{align*}
where the last inequality follows from the local doubling property of $v$. Applying this estimate with both signs of $\beta$, we obtain \textup{(iv)} by \eqref{eq:twoavg}.

Conversely, suppose that \textup{(iv)} holds. Let $a=\rho(x)$, $b=\rho(y)$, $D_x=B(x,\tau a)$ and $D_y=B(y,\tau b)$, and assume that $d=d(x,y)$ is sufficiently large. Take $T=C_1a^2(1+d)^k$ with $k$ sufficiently large. It follows from \eqref{eq:jointheat}, \eqref{eq:Gdecay} and \eqref{eq:Glocal} that uniformly on $D_x\times D_y$,
\begin{align*}
\int_T^\infty p_t(u,v)\,\dd t\le\frac12G(u,v).
\end{align*}
Indeed, the integral on the left is at most $Ca^{2-n}\e^{-c(1+d)^2}$ if $k\beta/2\ge2$, where the exponent in this condition is the decay exponent in the heat kernel estimate above. By the semigroup property, we have
\begin{align}\label{eq:middle}
G(u,v)\lesssim\int_0^T\int_{B(x,l)}p_{\frac t2}(u,z)p_{\frac t2}(z,v)\,\dd z\,\dd t,
\end{align}
where $l=C_2(1+d)\sqrt T$. For the integral over $|x-z|>l$, the Gaussian bound gives
\begin{align*}
C\int_0^Tt^{-\frac n2}\e^{-\frac{cl^2}t}\,\dd t\le C'T^{1-\frac n2}\e^{-\frac{c'l^2}T}\le\frac{G(u,v)}4
\end{align*}
for $C_2$ sufficiently large by \eqref{eq:d} and \eqref{eq:Gdecay}. We now multiply \eqref{eq:middle} by $w(u)^\beta w(v)^{-\beta}$ and integrate over $D_x\times D_y$. By symmetry, Tonelli's theorem and \textup{(iv)}, the right-hand side is bounded by
\begin{align*}
C\int_0^T\int_{B(x,l)}H_{\frac t2}(w^\beta)(z)H_{\frac t2}(w^{-\beta})(z)\,\dd z\,\dd t\lesssim Tl^n.
\end{align*}
By \eqref{eq:A} and \eqref{eq:localcomp}, there are subsets of $D_x,D_y$ of fixed positive relative measure on which $w\asymp W(x),W(y)$, respectively. This follows by applying Chebyshev's inequality to $w$ and $\sigma$. Hence
\begin{align*}
G(x,y)a^nb^n\left(\frac{W(x)}{W(y)}\right)^\beta\lesssim Tl^n.
\end{align*}
Multiplying both sides by $|x-y|^{n-2}/(a^nb^n)$, we see that the right-hand side is bounded by a constant times a fixed power of $1+d$ in view of \eqref{eq:d}. Hence by \eqref{eq:heatgreen} we have
\begin{align*}
\mathcal H_V(x,y)\left(\frac{W(x)}{W(y)}\right)^\beta\lesssim(1+d)^D.
\end{align*}
We next multiply by $\mathcal H_V(x,y)^\varepsilon$ with $0<\varepsilon<p\beta-1$ and apply \eqref{eq:shen}. Raising the resulting inequality to the power $1/(p\beta)$ gives \eqref{eq:G} with $\theta=(1+\varepsilon)/(p\beta)$. For bounded $d$ we use \eqref{eq:localcomp}.

We now turn to \textup{(v)} and \textup{(vi)}. For $0<b<1$, the estimates for $\Psi_x$ in Section~\ref{sec:pre} give $\rho(x)\le\rho_{bV}(x)\lesssim_b\rho(x)$. Hence \eqref{eq:A} is unchanged and the two distances are comparable. Under \eqref{eq:A} the corresponding critical averages of $w$ are also comparable. Suppose that \textup{(i)} holds and choose $\theta<b<1$. By \eqref{eq:gcompare} we have
\begin{align*}
\mathcal H_{bV}(x,y)^{\frac\theta b}\left(\frac{W(x)}{W(y)}\right)^{\frac1p}\le\mathcal H_V(x,y)^\theta\left(\frac{W(x)}{W(y)}\right)^{\frac1p}\lesssim1.
\end{align*}
Proposition~\ref{prop:heatgeneral} now implies \textup{(vi)} and hence \textup{(v)}. Conversely, suppose that \textup{(v)} holds. Applying the same proposition to $bV$, we obtain \eqref{eq:A} and \eqref{eq:poly} for $bV$. Hence
\begin{align*}
\mathcal H_V(x,y)\left(\frac{W(x)}{W(y)}\right)^{\frac1p}\lesssim\e^{-c(1-b)d(x,y)}(1+d(x,y))^D
\end{align*}
by the first inequality in \eqref{eq:gcompare}. This gives \eqref{eq:exp} and hence \textup{(i)}.

The remaining assertions follow from Theorems~\ref{thm:main}\,\textup{(ii)} and~\ref{thm:rough}.
\end{proof}

\section{The strict exponent for the heat maximal operator}\label{sec:strict}

\subsection{A maximal estimate for powers of a positive operator}
We first prove an estimate for the powers of a positive operator. Note that the estimate is uniform in the choice of the measure space and the operator.

\begin{lemma}\label{lem:powers}
Let $1<r<p<\infty$, $0<q<1$ and $M\ge1$. Suppose that $T$ is a positive integral operator on a $\sigma$-finite measure space $(X,\mu)$ and that
\begin{align}\label{eq:powers}
T\mathbf1\le q,\qquad\|T\|_{r\to r}\le M,\qquad\left\|\sup_{j\ge0}T^j|f|\right\|_p\le M\|f\|_p.
\end{align}
Then there exist constants $C,c>0$ depending only on $p,r,q,M$ such that
\begin{align*}
\|T^j\|_{L^p(\mu)\to L^p(\mu)}\le C\e^{-cj},\qquad j\ge0.
\end{align*}
\end{lemma}

\begin{proof}
We need only find an integer $m$ independent of $T$ such that $\|T^m\|_{p\to p}\le1/2$. Otherwise, for each $m$ we can choose $T$ and $u\ge0$ such that $\|u\|_p=1$ and $\|T^mu\|_p>1/2$. In what follows, $T,\mu$ and the functions may depend on $m$. Let $F=\sum_{j=0}^{m-1}T^ju$. By \eqref{eq:powers}, we have
\begin{align*}
\frac m{(2M)^p}\le\sum_{j=0}^{m-1}\|T^ju\|_p^p\le\int_XF\big(\sup_{j\ge0}T^ju\big)^{p-1}\,\dd\mu\le M^{p-1}\|F\|_p.
\end{align*}
Since $TF-F=T^mu-u$, we normalize the sum to get $f\ge0$ with $\|f\|_p=1$ and $\|Tf-f\|_p=O(m^{-1})$. Adding a strictly positive function of norm at most $m^{-1}$ and normalizing again, we may assume that $0<f<\infty$ everywhere after changing $f$ on a set of measure zero. Let $l=\lfloor\sqrt m\rfloor$ and define
\begin{align*}
g=\frac1l\sum_{i=0}^{l-1}(T^*)^i(f^{p-1}).
\end{align*}
Then we have
\begin{align}\label{eq:almost}
\|g\|_{p'}\le M,\quad\|T^*g-g\|_{p'}\le\frac{M+1}l,\quad\int_Xfg\,\dd\mu\longrightarrow1.
\end{align}
Here the last limit follows from the estimate $\|T^if-f\|_p\lesssim i/m$.

Write $Tu(x)=\int_Xu(y)T(x,\dd y)$. Now fix $k\ge1$ and define a measure on the paths of length $k$ by
\begin{align}\label{eq:pathmeasure}
g(x_0)\,\dd\mu(x_0)T(x_0,\dd x_1)\cdots T(x_{k-1},\dd x_k)f(x_k).
\end{align}
Note that the mass of this measure tends to one. Integrating out the first variable replaces $g$ by $T^*g$, while integrating out the last variable replaces $f$ by $Tf$. The total variations of the differences between these marginals and the measure for $k-1$ steps are bounded respectively by
\begin{align*}
M\|T^*g-g\|_{p'}\|f\|_p,\qquad M\|g\|_{p'}\|Tf-f\|_p.
\end{align*}
Both bounds tend to zero. We now consider the increments
\begin{align*}
Z_j=\log f(x_j)-\log f(x_{j-1}).
\end{align*}
For $k=1$, the measure of $\{Z_1<-s\}$ is at most $q\e^{-s}\int_Xgf\,\dd\mu$. To estimate the other tail, let $\alpha=p/r-1>0$. Then
\begin{align*}
\int_{\{f(y)>\e^sf(x)\}}f(y)T(x,\dd y)&\le\min\{Tf(x),\e^{-\alpha s}f(x)^{-\alpha}T(f^{1+\alpha})(x)\}\\
&\le|Tf(x)-f(x)|+\e^{-\frac{\alpha s}{1+\alpha}}T(f^{1+\alpha})(x)^{\frac1{1+\alpha}}.
\end{align*}
Here we used $\min\{a,b\}\le a^{\alpha/(1+\alpha)}b^{1/(1+\alpha)}$ in the last inequality. The $L^p$ norm of the last term is at most $M^{1/(1+\alpha)}\e^{-\alpha s/(1+\alpha)}$ by the $L^r$ estimate. Integrating against $g$, we obtain the desired upper tail estimate.

Fix $k$. By the one-step tail estimates and the bounds for the marginals, the finite measures induced by $(Z_1,\ldots,Z_k)$ under \eqref{eq:pathmeasure} are tight as $m\to\infty$. We may pass to a common subsequence along which these measures converge weakly for every $k$. The limiting measures are probability measures since the masses tend to one. By \eqref{eq:almost} and the estimates for the marginals, these measures agree on overlapping blocks. In particular, all blocks of $k$ consecutive increments have the same distribution, and $Z_1$ has finite second moment in the limit. Denote by $\mathbb E$ and $\mathbb P$ the expectation and probability with respect to these distributions. For the one-step measure, $\int\e^{-Z_1}$ is bounded by $q\int_Xgf\,\dd\mu$. By truncation and Jensen's inequality, we obtain $\mathbb EZ_1\ge-\log q>0$. More generally, for $D_k=(Z_1+\cdots+Z_k)/k$,
\begin{align*}
\mathbb E\e^{-kD_k}\le q^k,\qquad\mathbb P\{D_k\le b\}\le\e^{-bk},\qquad b=-\frac12\log q.
\end{align*}
Indeed, the integral of $\e^{-kD_k}$ with respect to the measure in \eqref{eq:pathmeasure} is $\int_XgfT^k\mathbf1\,\dd\mu$.

We next show that the averages over consecutive blocks are nearly equal. Fix an integer $J\ge2$ and let $v_0,\ldots,v_{J-1}$ denote the averages over successive blocks of $k$ increments. Then
\begin{align*}
\frac1J\sum_{i=0}^{J-1}\mathbb E|v_i-D_{Jk}|^2=\mathbb ED_k^2-\mathbb ED_{Jk}^2.
\end{align*}
Let $k$ run through the powers of $J$. The right-hand side tends to zero since the corresponding series telescopes. Choose $B>b$ sufficiently large so that $\mathbb EZ_1^2/B^2<1/8$. Since $\mathbb ED_k^2\le\mathbb EZ_1^2$, for any given $J$ and $\eta>0$ we can choose $k$ so large that the event
\begin{align}\label{eq:good}
b<v_0<B,\qquad|v_i-v_0|<\eta\quad(1\le i<J)
\end{align}
has probability greater than $3/4$. Since this event is open in the space of increments, for all sufficiently large $m$ the set of paths satisfying \eqref{eq:good} has measure greater than $1/2$ in \eqref{eq:pathmeasure} with $Jk$ steps.

Now fix $0<\delta<1/4$. Take $J>2+4B/(b\delta)$ and $\eta=B/(2J)$, choose $k$ as above and set $L_0=4Bk/\delta$. For $0\le s<1$, define
\begin{align*}
f_s=f\mathbf1_{\{\operatorname{dist}\left(\frac{\log f}{L_0}-s,\mathbb Z\right)<\delta\}}.
\end{align*}
For any path satisfying \eqref{eq:good}, we can choose $1\le j<J$ depending only on the first $k$ steps and $s$ such that
\begin{align*}
\operatorname{dist}\left(\frac{\log f(x_k)+jkv_0}{L_0}-s,\mathbb Z\right)<\frac\delta2.
\end{align*}
Indeed, the distance between successive points is at most $\delta/4$ and the points cover a full period. Replacing $\log f(x_k)+jkv_0$ by $\log f(x_{(j+1)k})$, we introduce an error of at most $Jk\eta<\delta L_0/2$. Hence $f_s(x_{(j+1)k})=f(x_{(j+1)k})$.

Partition the initial segments of length $k$ into sets $E_j(s)$ according to the least such $j$, taking $j=1$ if there is no such index. Denote by $\dd\nu_k$ the measure in \eqref{eq:pathmeasure} for $k$ steps with the last factor $f(x_k)$ omitted. For a path satisfying the above block estimates with initial segment in $E_j(s)$, we have $f_s=f$ at step $(j+1)k$. Dropping all other restrictions after step $k$, we obtain
\begin{align*}
\frac12&\le\sum_{j=1}^{J-1}\int_{E_j(s)}T^{jk}\big(\mathbf1_{\{f_s=f\}}T^{(J-j-1)k}f\big)(x_k)\,\dd\nu_k\\
&\le\sum_{j=1}^{J-1}\int_{E_j(s)}T^{jk}f_s(x_k)\,\dd\nu_k+o(1)\\
&\le\int_X(T^*)^kg\,\sup_{i\ge0}T^if_s\,\dd\mu+o(1)\le M^3\|f_s\|_p+o(1).
\end{align*}
Indeed, for each $j$, the error in the second line is bounded by $M^2\|g\|_{p'}\|T^{(J-j-1)k}f-f\|_p$, which tends to zero uniformly in $s$ for fixed $J,k$. Finally, note that
\begin{align*}
\int_0^1\|f_s\|_p^p\,\dd s=2\delta.
\end{align*}
Integrating in $s$ and letting $m\to\infty$, we obtain $1/2\le M^3(2\delta)^{1/p}$, a contradiction for sufficiently small $\delta$.
\end{proof}

\subsection{Application to the heat maximal operator}
We now show that \eqref{eq:H} implies \eqref{eq:G} under the additional assumption \eqref{eq:flat}. By \eqref{eq:flat}, the balls used in the proof of Proposition~\ref{prop:heatstrict} can have radii arbitrarily large compared with the critical radii at their centers. The same constant $A$ then works for all these balls in the following lemma.

\begin{lemma}\label{lem:dirichlet}
Suppose that \eqref{eq:H} holds. Let $D$ be a Euclidean ball on which $A^{-1}a\le\rho\le Aa$ for some $a>0$ and $A\ge1$. We denote the Dirichlet heat semigroup of $L$ in $D$ by $H_t^D$. Then
\begin{align*}
\|H_t^D\|_{L^p(D,W)\to L^p(D,W)}\le C\e^{-\frac{ct}{a^2}},\qquad t>0.
\end{align*}
Here the constants depend on $A$ and the bounds in \eqref{eq:H} and \eqref{eq:A}, and are independent of $a$ and $D$.
\end{lemma}

\begin{proof}
By \eqref{eq:smoothweight}, $H^*$ is bounded on $L^p(W)$. Take $T=H_{A^2a^2}^D$. Applying the semigroup property and using domination by $H_t$, we obtain the maximal estimate in \eqref{eq:powers}. The contraction estimate $T\mathbf1\le q<1$ follows from \eqref{eq:kill}. Now divide the line segment joining $x$ and $y$ in $D$ into intervals of length at most $a/A$. Applying \eqref{eq:localcomp} to the endpoints of each interval, we have
\begin{align*}
\frac{W(x)}{W(y)}\le C\e^{\frac{C_A|x-y|}a},\qquad x,y\in D.
\end{align*}
Thus for $r=(1+p)/2$ the kernel of $W^{1/r}TW^{-1/r}$ is bounded by $Ca^{-n}\e^{-c|x-y|^2/a^2}$. This gives the required $L^r(W)$ estimate. Applying Lemma~\ref{lem:powers}, we obtain the desired inequality at integer multiples of $A^2a^2$. For the remaining time we use \eqref{eq:smoothweight}.
\end{proof}

\begin{proposition}\label{prop:heatstrict}
Assume that \eqref{eq:flat} and \eqref{eq:H} hold. Then \eqref{eq:G} holds.
\end{proposition}

\begin{proof}
By Lemma~\ref{lem:pexp}, it suffices to show that
\begin{align}\label{eq:Pdec}
\|P^j\|_{L^p(W)\to L^p(W)}\lesssim\e^{-\eta j}
\end{align}
for some $\eta>0$. Here $P$ denotes the averaged Poisson operator defined in Section~\ref{sec:poisson}. By \eqref{eq:Pbound} and \eqref{eq:localcomp}, this operator is bounded on $L^p(W)$.

First take $D$ as in Lemma~\ref{lem:dirichlet} and define
\begin{align*}
P_Df(x)=\mathbf1_{\{\operatorname{dist}(x,D^c)>C_0\rho(x)\}}Pf(x).
\end{align*}
Taking $C_0$ sufficiently large, we have $B(z,2\lambda\rho(z))\subset D$ whenever the indicator function is one and $P(x,z)>0$. This follows from \eqref{eq:rho}. Let $G_D=\int_0^\infty H_t^D\,\dd t$ and set
\begin{align*}
\widetilde Qf(z)=\mathbf1_{\{\operatorname{dist}(z,D^c)>2\lambda\rho(z)\}}Qf(z).
\end{align*}
Extend the functions by zero outside $D$. Where the indicator function in the definition of $P_D$ is one, the Dirichlet decomposition on the smaller balls gives $G_D=Q+P_DG_D$. At all other points we have $G_D\ge\widetilde Q$ by domain monotonicity. Thus $G_D\ge\widetilde Q+P_DG_D$. Our choice of $C_0$ gives $P_D\widetilde Q=P_DQ\ge c_Aa^2P_D$ by \eqref{eq:PQ}. Therefore,
\begin{align*}
\sum_{j\ge1}P_D^j\le C_Aa^{-2}G_D,\qquad a^{-2}\|G_D\|_{L^p(D,W)\to L^p(D,W)}\lesssim_A1
\end{align*}
by Lemma~\ref{lem:dirichlet}. Now let $T$ be any positive operator for which $B=\sum_{j\ge1}T^j$ is bounded. Choose $\varepsilon>0$ such that $\varepsilon\|B\|<1$. The identity
\begin{align}\label{eq:series}
\sum_{l\ge1}\varepsilon^lB^l=\sum_{j\ge1}\varepsilon(1+\varepsilon)^{j-1}T^j
\end{align}
follows by counting the $\binom{j-1}{l-1}$ ways of expressing $j$ as a sum of $l$ positive integers. In particular, we obtain $\|P_D^j\|_{L^p(W)\to L^p(W)}\le C\e^{-cj}$ uniformly in $a,D$.

Now fix an integer $m\ge1$. For each ball $B_i$ in the covering, let $a_i=\rho(z_i)$ and $D_i=B(z_i,C_1ma_i)$, where $C_1>2A(C_0+2\lambda+1)$. By \eqref{eq:flat}, we have $A^{-1}a_i\le\rho\le Aa_i$ throughout $D_i$ whenever the center lies outside a compact set depending on the number of steps. Hence every path of $m$ steps starting in $B_i$ stays in $D_i$, and the first $m$ centers are admissible for $P_{D_i}$. Consequently,
\begin{align*}
\mathbf1_{B_i}P^mf=\mathbf1_{B_i}P_{D_i}^m(f\mathbf1_{D_i}).
\end{align*}
The overlap of the enlarged balls with these centers is bounded by $Cm^n$. Indeed, at any common point the radii of these balls are comparable to $m$ times the critical radius at that point. The bound then follows by comparing the volumes of the smaller disjoint balls in the covering. Summing over $i$, we obtain a compact ball $K=K_m$ such that
\begin{align*}
\|\mathbf1_{K^c}P^m\|_{L^p(W)\to L^p(W)}\le Cm^{\frac np}\e^{-cm}.
\end{align*}
Take $m$ sufficiently large so that the right-hand side is at most $1/2$. Then the norms of the powers of $S=\mathbf1_{K^c}P\mathbf1_{K^c}$ decrease exponentially, since $S^m\le\mathbf1_{K^c}P^m$.

On the other hand, we have $\|\mathbf1_KP^j\mathbf1_K\|_{L^p(W)\to L^p(W)}\lesssim_Kq_0^{j-1}$ for $j\ge1$. In fact, $f\mapsto P(\mathbf1_Kf)$ maps $L^p(W)$ into $L^\infty$ by \eqref{eq:Pbound}, since every step ending in $K$ starts in a fixed compact set. For the other steps we use $P\mathbf1\le q_0$. Dividing the paths according to their first and last visits to $K$, we obtain, for $j\ge0$,
\begin{align*}
P^j=S^j\mathbf1_{K^c}+\sum_{r+s+l=j}A_r\,\mathbf1_KP^s\mathbf1_K\,B_l,
\end{align*}
where $A_0=B_0=I$ and, for $i\ge1$,
\begin{align*}
A_i=S^{i-1}\mathbf1_{K^c}P,\qquad B_i=P\mathbf1_{K^c}S^{i-1}.
\end{align*}
This proves \eqref{eq:Pdec} since the convolution of three exponentially decreasing sequences decreases exponentially.
\end{proof}

\subsection{Potentials with bounded critical radius}
We next consider the polynomial case, in which we only assume comparability of the critical radii. By the following lemma, it suffices to consider the points where $\rho$ is small. We use the notation $P_s,Q_s,G_s$ of Section~\ref{sec:poisson}. The estimates below are uniform once we fix $n,p,q$, the reverse H\"older constant and the bound in \eqref{eq:H}.

\begin{lemma}\label{lem:smalla}
Assume that $\rho\le1$ and that \eqref{eq:H} holds. If for some $a_0>0$ and some integer $N\ge1$ we have
\begin{align}\label{eq:smallP}
\|\mathbf1_{\{\rho<a_0\}}P^N\|_{L^p(W)\to L^p(W)}\le\frac12,
\end{align}
then \eqref{eq:exp} holds, where the constants may also depend on $a_0$ and $N$.
\end{lemma}

\begin{proof}
We first prove that for some $s>0$ and $1<r<p$ we have
\begin{align}\label{eq:shift}
\|G_s(m^2f)\|_{L^b(W)}\lesssim\|f\|_{L^b(W)},\qquad b=r,p.
\end{align}
By the maximum principle, $P_s\le P$. We now give a better estimate on $\{\rho\ge a_0\}$. In $D=B(x,l)$, consider the solution of the Dirichlet problem for $-\Delta+s^2$ with boundary value one. Its value at $x$ is at most $2n\e^{-sl/\sqrt n}$. Indeed, the solution is bounded above by
\begin{align*}
z\longmapsto\sum_{i=1}^n\frac{\cosh(s(z_i-x_i))}{\cosh\left(\frac{sl}{\sqrt n}\right)}.
\end{align*}
By rotation invariance, the Poisson kernel at the center is constant on $\partial D$. Comparing with the Poisson kernel for $L+s^2$ and using \eqref{eq:Pbound}, we obtain
\begin{align*}
\mathbf1_{\{\rho\ge a_0\}}P_s\le C\e^{-csa_0}P.
\end{align*}
Since $P_s\le P$, it follows from \eqref{eq:smallP} that
\begin{align*}
\|P_s^N\|_{L^p(W)\to L^p(W)}\le\frac12+C\e^{-csa_0}\|P^N\|_{L^p(W)\to L^p(W)}\le\frac34
\end{align*}
for a fixed sufficiently large $s$. By \eqref{eq:Pbound} and \eqref{eq:localcomp}, $P$ is bounded on $L^b(W)$ for every $1<b<\infty$. Interpolating with the estimate for $b=(1+p)/2$, we obtain $\|P_s^N\|_{L^r(W)\to L^r(W)}<1$ for some $r<p$. Hence the powers of $P_s$ are summable in both operator norms. Also note that $Q_s\le Q$ and that $Q(m^2|f|)$ is bounded by the local maximal function as in the proof of Lemma~\ref{lem:pexp}. Since $P_s\mathbf1\le q_0$, we may iterate \eqref{eq:split} to obtain $G_s=\sum_{j\ge0}P_s^jQ_s$ as in the case $s=0$. This proves \eqref{eq:shift}.

We next prove that $H_1$ is bounded on $L^r(W)$. If $|x-y|\le c\rho(y)$, then $\rho(y)\asymp\rho(x)$ by \eqref{eq:rho}, and we apply the Gaussian bound and the local maximal estimate with weight $W$. For the remaining pairs we use symmetry and apply \eqref{eq:submean} at $y$ with radius $c'\rho(y)$. Since $\e^{-s^2t}\ge\e^{-s^2}$ for $0<t<1$, it follows from Harnack's inequality that
\begin{align*}
p_1(x,y)\lesssim_sm(y)^2G_s(x,y).
\end{align*}
Here Harnack's inequality for $L+s^2$ holds uniformly on balls of radius $c'\rho(y)$ by \eqref{eq:kato} and the inequality $s^2\rho(y)^2\le s^2$. We may decrease $c'$ depending on $s,c$ in the proof of \eqref{eq:hpos}. Thus the claim follows from \eqref{eq:shift}. Since $\rho\le1$, we have $H_1\mathbf1\le q_*$ by \eqref{eq:kill}. We can now apply Lemma~\ref{lem:powers} to $H_1$ by \eqref{eq:smoothweight}. Writing $t=k+u$, where $k\in\mathbb N_0$ and $0\le u<1$, and using the uniform estimate for $H_u$, we obtain
\begin{align*}
\|H_t\|_{L^p(W)\to L^p(W)}\lesssim\e^{-ct},\qquad t>0.
\end{align*}
Thus $G$ is bounded on $L^p(W)$. For $f\ge0$, using the semigroup property, Tonelli's theorem and the identity $s^2\int_0^t\e^{-s^2u}\,\dd u=1-\e^{-s^2t}$, we obtain
\begin{align*}
G(m^2f)=G_s(m^2f)+s^2GG_s(m^2f).
\end{align*}
From \eqref{eq:shift} we see that $Gm^2$ is bounded on $L^p(W)$. Applying \eqref{eq:PQ} with $s=0$, we have $PQm^2\gtrsim P$ since consecutive radii are comparable. Consequently,
\begin{align*}
\sum_{j\ge1}P^j\lesssim\sum_{j\ge1}P^jQm^2\le Gm^2.
\end{align*}
The proof is complete by \eqref{eq:series} and Lemma~\ref{lem:pexp}.
\end{proof}

\subsection{An induction on the degree of a polynomial}

\begin{proposition}\label{prop:polynomial}
Suppose that \eqref{eq:RH} and \eqref{eq:polynomial} hold, where $F$ is a polynomial of degree $h$. If \eqref{eq:H} holds, then both \eqref{eq:A} and \eqref{eq:G} hold. Here the constants in \eqref{eq:exp} depend only on $n,p,h,\alpha,A$, the exponent and constant in \eqref{eq:RH} and the norm in \eqref{eq:H}.
\end{proposition}

\begin{proof}
We have already proved \eqref{eq:A}. We shall prove \eqref{eq:exp} by induction on $h$, allowing any fixed $A$ at each step. Note that for polynomials of degree at most $h$, the maximum absolute value on the closed unit ball and the $L^\alpha$ mean on this ball are both comparable to the largest absolute value of the coefficients. To see this, normalize this last quantity to be one and use compactness. Applying this observation to $F(x+r\,\cdot)$, we obtain $\sup_B|F|^\alpha\lesssim_{h,\alpha}\avg{|F|^\alpha}B$ and
\begin{align*}
r^{2-n}\int_{B(x,r)}|F|^\alpha\asymp_{h,\alpha}\sum_{|\nu|\le h}r^{2+\alpha|\nu|}|\partial^\nu F(x)|^\alpha.
\end{align*}
Thus by \eqref{eq:polynomial}, we have
\begin{align}\label{eq:polyM}
m(x)\asymp M_F(x)=\sum_{|\nu|\le h}|\partial^\nu F(x)|^{\frac1{\frac2\alpha+|\nu|}}.
\end{align}
Since some derivative of order $h$ is a nonzero constant, we have $\sup_x\rho(x)<\infty$. Replacing $V,F,w$ by
\begin{align*}
a^2V(x+a\,\cdot),\qquad a^{\frac2\alpha}F(x+a\,\cdot),\qquad w(x+a\,\cdot)
\end{align*}
changes the critical radius at $z$ to $\rho(x+az)/a$ and preserves \eqref{eq:polynomial}. The heat kernel of the scaled potential at $(u,v)$ is $a^np_{a^2t}(x+au,x+av)$. In particular, $\mathcal H$ for this potential at $(u,v)$ equals $\mathcal H_V(x+au,x+av)$. Thus the quantities in \eqref{eq:H} and \eqref{eq:exp} are unchanged. We may therefore assume that $\sup_x\rho(x)=1$. If $h=0$, then $\inf_x\rho(x)\ge A^{-2}$, and \eqref{eq:smallP} holds with $a_0=A^{-2}/2$ and $N=1$. This proves the initial case by Lemma~\ref{lem:smalla}.

Now let $h\ge1$ and assume that the assertion holds for polynomials of lower degree. To prove \eqref{eq:smallP}, we first estimate the kernel of the corresponding power of the Poisson operator. Note that on the support of $P^N(x,y)$ we have $d(x,y)\le C_0N$. Moreover,
\begin{align}\label{eq:last}
P^N(x,y)\lesssim\min\{q_0^{N-1}m(y)^n,\ G(x,y)m(y)^2\}.
\end{align}
To obtain the first estimate, apply \eqref{eq:Pbound} to the last step and use $P\mathbf1\le q_0$ for the remaining steps. The second follows from $P^N\lesssim P^NQm^2\le Gm^2$ by \eqref{eq:PQ} and \eqref{eq:split}. By \eqref{eq:poly} and \eqref{eq:shen}, we have $(W(x)/W(y))^{1/p}\lesssim\e^{Cd(x,y)}$. Choose $\delta>0$ sufficiently small so that $q_0\e^{C\delta}<1$.

We claim that there exist constants $C_1,c_1>0$ independent of $N$ with the following property. For each sufficiently large $N$ we can choose $a_0=a_0(N)>0$ such that for $\rho(x)<a_0$ and $\delta N\le d(x,y)\le C_0N$,
\begin{align}\label{eq:ann}
\mathcal H_V(x,y)\left(\frac{W(x)}{W(y)}\right)^{\frac1p}\le C_1\e^{-c_1N}.
\end{align}
We first show how the claim implies the desired result. For $d(x,y)<\delta N$, we use the first estimate in \eqref{eq:last}. On the remaining part of the support, $r=|x-y|\ge\max\{\rho(x),\rho(y)\}$ for sufficiently large $N$. By \eqref{eq:heatgreen} and \eqref{eq:d}, we have
\begin{align*}
G(x,y)m(y)^2&\lesssim(1+N)^Dm(y)^n\left(\frac r{\rho(y)}\right)^{2-n}\mathcal H_V(x,y)\\
&\lesssim(1+N)^{D'}m(y)^n\mathcal H_V(x,y).
\end{align*}
The second inequality also holds for $n=1$, since $r/\rho(y)$ grows at most polynomially in $1+N$. Applying \eqref{eq:ann} and absorbing the polynomial factor into the exponential, we see that the kernel after conjugation by $W^{1/p}$ is bounded by
\begin{align*}
C\e^{-cN}m(y)^n\mathbf1_{\{d(x,y)\le C_0N\}}\qquad\text{when }\rho(x)<a_0.
\end{align*}
The integrals of this bound in $x$ and in $y$ are at most $C(1+N)^D\e^{-cN}$ by \eqref{eq:d}. For $N$ sufficiently large this proves \eqref{eq:smallP}, and we can apply Lemma~\ref{lem:smalla}.

We now prove the claim. Fix $N$ and take any sequence of normalized potentials $V_j$ and corresponding polynomials $F_j$ satisfying \eqref{eq:polynomial}. Choose weights $w_j$ and points $x_j,y_j$ such that the norms in \eqref{eq:H} are uniformly bounded and
\begin{align*}
a_j=\rho_j(x_j)\longrightarrow0,\qquad\delta N\le d_j(x_j,y_j)\le C_0N.
\end{align*}
Here we keep the reverse H\"older bounds and the parameters in \eqref{eq:polynomial} fixed. Let $W_j$ denote the corresponding critical averages. Set $z_j=(y_j-x_j)/a_j$, $v_j(u)=W_j(x_j+a_ju)/W_j(x_j)$ and
\begin{align*}
U_j(u)=a_j^2V_j(x_j+a_ju),\qquad\widetilde F_j(u)=a_j^{\frac2\alpha}F_j(x_j+a_ju).
\end{align*}
By \eqref{eq:d}, we may pass to a subsequence such that $z_j\to z\ne0$. Since $\rho_{U_j}(0)=1$, we have $M_{\widetilde F_j}(0)\asymp1$ by \eqref{eq:polyM}. Hence the coefficients of $\widetilde F_j$ are uniformly bounded and at least one is bounded away from zero in absolute value. For $|\nu|=h$, it follows from \eqref{eq:polyM} and $\inf m_j=1$ that
\begin{align*}
|\partial^\nu\widetilde F_j|=a_j^{\frac2\alpha+h}|\partial^\nu F_j|\lesssim a_j^{\frac2\alpha+h}\longrightarrow0.
\end{align*}
Passing to a further subsequence, we may assume that the polynomials converge coefficientwise to a nonzero polynomial $F_0$ of degree less than $h$.

By normalization, $\int_{B(0,1)}U_j=1$. It follows from the self-improvement property in Section~\ref{sec:pre} that the potentials $U_j$ satisfy a uniform $RH_b$ estimate for some $b>q$. In particular, $b>\max\{1,n/2\}$. By doubling, we may pass to a subsequence converging weakly in $L^b$ on bounded sets to $U$. The limit has integral one over $B(0,1)$ and satisfies the original $RH_q$ inequality with the same constant by weak lower semicontinuity. Applying Lemma~\ref{lem:heatlimit} with exponent $b$, we obtain locally uniform convergence of the heat kernels for positive times and
\begin{align*}
\mathcal H_{U_j}(0,z_j)\longrightarrow\mathcal H_U(0,z).
\end{align*}
Now fix $u$. Since $M_{\widetilde F_j}(u)\to M_{F_0}(u)>0$, we have
\begin{align}\label{eq:limradius}
\rho_U(u)\asymp M_{F_0}(u)^{-1}\asymp\rho_{|F_0|^\alpha}(u)
\end{align}
where the constants are independent of $N$ and the sequence chosen. Indeed, for sufficiently large $j$, the same comparison holds for $\rho_{U_j}(u)$ by \eqref{eq:polyM}. Applying the estimates for $\Psi_x(r)$ in Section~\ref{sec:pre}, we obtain
\begin{align*}
r^{2-n}\int_{B(u,r)}U_j\begin{cases}\le\frac12&\text{if }r\le\frac c{M_{F_0}(u)},\\
\ge2&\text{if }r\ge\frac C{M_{F_0}(u)}.\end{cases}
\end{align*}
Passing to the limit for each fixed $r$ gives \eqref{eq:limradius}. Since $M_{\widetilde F_j}\to M_{F_0}$ uniformly on compact sets, we integrate \eqref{eq:polyM} along any fixed curve from $0$ to $z$ and then along the line segment from its endpoint to $z_j$. Thus we obtain
\begin{align*}
\delta N\le\limsup_jd_{U_j}(0,z_j)\lesssim d_U(0,z)
\end{align*}
by taking the infimum over all such curves.

By \eqref{eq:localcomp} and \eqref{eq:d}, both $v_j$ and $1/v_j$ are uniformly bounded on compact sets. Passing to a subsequence, we may assume that $v_j\overset*\rightharpoonup v$ in $L^\infty$ on every compact set. It follows from \eqref{eq:smoothweight} that the heat maximal estimates for $U_j$ on $L^p(v_j)$ hold with a uniform constant. Now take a bounded compactly supported function $f$, replace the supremum by the maximum over finitely many times and integrate over a fixed ball. By Lemma~\ref{lem:heatlimit}, the maxima converge uniformly on this ball. Using the local bounds for $v_j$ and passing to the weak-* limit, we obtain
\begin{align*}
\int_{B(0,R)}\left(\max_{1\le i\le k}H_{t_i}^U|f|\right)^pv\le C\int_{\R^n}|f|^pv,
\end{align*}
with the same constant for all $R,k$ and $t_i>0$. Letting the radius tend to infinity and then exhausting the positive rationals by finite sets, we obtain the same estimate for $U$ on $L^p(v)$.

Denote by $W_U$ the averages of $v$ over the critical balls of $U$. We have
\begin{align*}
W_U(0)\asymp1,\qquad W_U(z)\asymp v_j(z_j)\quad(j\text{ large}),
\end{align*}
with constants independent of $N$. Indeed, by \eqref{eq:polyM} and \eqref{eq:limradius}, the critical radii of $U_j$ at $0,z_j$ are comparable to those of $U$ at $0,z$, respectively. In particular, $|z_j-z|\le\rho_U(z)$ for sufficiently large $j$. Applying \eqref{eq:d} and \eqref{eq:localcomp}, we obtain
\begin{align*}
v_j(u)\asymp1\quad(u\in B(0,\rho_U(0))),\qquad v_j(u)\asymp v_j(z_j)\quad(u\in B(z,\rho_U(z))).
\end{align*}
The index from which these estimates hold may depend on $N$, but the constants are uniform. On each of the two fixed balls the averages converge to the corresponding average of $v$.

In view of \eqref{eq:limradius}, we can now apply the induction hypothesis to $U,v$ with the polynomial $F_0$. Hence
\begin{align*}
\limsup_j\mathcal H_{U_j}(0,z_j)v_j(z_j)^{-\frac1p}&\lesssim\mathcal H_U(0,z)\left(\frac{W_U(0)}{W_U(z)}\right)^{\frac1p}\\
&\lesssim\e^{-cd_U(0,z)}\lesssim\e^{-c_1N}.
\end{align*}
The constants are independent of both the sequence and $N$. If \eqref{eq:ann} failed for a larger fixed constant $C_1$, we could choose a sequence with $a_j\downarrow0$ violating this estimate, contrary to the above inequality. This proves the claim and completes the induction.
\end{proof}

\begin{proof}[Completion of the proof of Theorem~\ref{thm:main}]
Part \textup{(ii)} was proved in Section~\ref{sec:poisson}. Propositions~\ref{prop:heatgeneral} and~\ref{prop:heatstrict} give the general estimates and the assertion under \eqref{eq:flat}. By Proposition~\ref{prop:polynomial}, we obtain the remaining assertion in \textup{(iii)}. To prove \textup{(i)}, note that $\sup_B|F|^\alpha\lesssim\avg{|F|^\alpha}B$ as shown above. Hence $|F|^\alpha\in RH_q$ for every $q>1$, and \eqref{eq:polynomial} holds with $A=1$. Applying \textup{(ii)} and \textup{(iii)}, we complete the proof.
\end{proof}

\section{Comparison}\label{sec:comparison}

\subsection{The classical \texorpdfstring{$A_p$}{Ap} condition}
Recall that when $V=0$, both classes of weights coincide with $A_p$. Under the assumption \eqref{eq:RH}, we have
\begin{align}\label{eq:inclusions}
A_p\subsetneq\{w:\eqref{eq:A}\text{ and }\eqref{eq:G}\text{ hold}\}\subseteq\{w:\eqref{eq:H}\text{ holds}\}.
\end{align}
If $q\ge n$ in \eqref{eq:RH}, we also have
\begin{align}\label{eq:inclusionsR}
A_p\subsetneq\{w:\eqref{eq:R}\text{ holds}\}\subseteq\{w:\eqref{eq:H}\text{ holds}\}.
\end{align}
The last two classes in \eqref{eq:inclusions} coincide if either \eqref{eq:flat} or \eqref{eq:polynomial} holds. In particular, for $V=|F|^\alpha$ as in Theorem~\ref{thm:main}\,\textup{(i)}, we have
\begin{align*}
A_p\subsetneq\{w:\eqref{eq:R}\text{ holds}\}=\{w:\eqref{eq:H}\text{ holds}\}.
\end{align*}
When $n\ge2$, there exist potentials satisfying \eqref{eq:RH} for which the Riesz transform weight class and $A_p$ are incomparable. For $n\ge3$, we also construct a potential for which \eqref{eq:RH} fails and the Riesz transform weight class is strictly smaller than $A_p$.

For example, the following table gives the range of $\lambda$ for each of the two estimates when $w(x)=(1+|x|)^\lambda$.
\begin{align*}
\begin{array}{c|cc}V&R&H^*\\
\hline0&(-n,n(p-1))&(-n,n(p-1))\\
\eqref{eq:RH},\ q\ge n&\R&\R\\
\varepsilon\mathbf1_{B(0,1)}&(p-n,n(p-1))&(-n,n(p-1))\end{array}
\end{align*}
In the last row we assume that $n\ge3$ and take $\varepsilon>0$ sufficiently small. We verify the first two rows below and the last one in Proposition~\ref{prop:compact}.

We first characterize the weights satisfying \eqref{eq:A} and \eqref{eq:G}.

\begin{proposition}\label{prop:factor}
Assume \eqref{eq:RH} and let $1<p<\infty$. Then \eqref{eq:A} and \eqref{eq:G} hold if and only if we can write $w=v\e^{p\varphi}$, where $v\in A_p$ and the real-valued measurable function $\varphi$ satisfies
\begin{align}\label{eq:factorG}
|\varphi(x)-\varphi(y)|\le\theta\log\frac1{\mathcal H_V(x,y)}+C,\qquad x\ne y,
\end{align}
for some $0<\theta<1$. In this case we may take $v=w/W$ and $\varphi=p^{-1}\log W$.
\end{proposition}

\begin{proof}
We first prove that \eqref{eq:A} alone implies $v=w/W\in A_p$. Let $B=B(x,r)$. If $r\le\rho(x)$, then $W(y)\asymp W(x)$ for every $y\in B$ by \eqref{eq:localcomp}. Hence
\begin{align*}
\avg vB\avg{v^{1-p'}}B^{p-1}\lesssim\avg wB\avg\sigma B^{p-1}\lesssim1.
\end{align*}
Now suppose that $r>\rho(x)$. Let $B_i$ run over the balls of the covering which intersect $B$. If $y\in B_i\cap B$, then by \eqref{eq:rho} we have
\begin{align*}
\rho(z_i)\asymp\rho(y)\lesssim\rho(x)\left(1+\frac r{\rho(x)}\right)^\gamma\lesssim r.
\end{align*}
Thus $B_i\subset CB$, and by bounded overlap we obtain $\sum_i|B_i|\lesssim|B|$. Since $\avg v{B_i}+\avg{v^{1-p'}}{B_i}\lesssim1$ by \eqref{eq:localcomp}, we have
\begin{align*}
\int_B(v+v^{1-p'})\le\sum_i\int_{B_i}(v+v^{1-p'})\lesssim|B|.
\end{align*}
Thus $v\in A_p$. By symmetry, \eqref{eq:G} implies \eqref{eq:factorG} with $\varphi=p^{-1}\log W$.

Conversely, using \eqref{eq:d} and \eqref{eq:shen} in \eqref{eq:factorG}, we obtain $|\varphi(y)-\varphi(x)|\lesssim1$ on $B_x$. Thus \eqref{eq:A} holds and $W(x)\asymp\e^{p\varphi(x)}\avg v{B_x}$. Set $D=B(x,|x-y|+\rho(x)+\rho(y))$. Since $B_x\cup B_y\subset D$, we have
\begin{align*}
\left(\frac{\avg v{B_x}}{\avg v{B_y}}\right)^{\frac1p}&\le\avg v{B_x}^{\frac1p}\avg{v^{1-p'}}{B_y}^{\frac1{p'}}\\
&\le[v]_{A_p}^{\frac1p}\frac{|D|}{|B_x|^{\frac1p}|B_y|^{\frac1{p'}}}\lesssim(1+d(x,y))^k
\end{align*}
for some $k>0$, where we have used \eqref{eq:d} in the last inequality. Choose $\theta<\theta_1<1$. Then
\begin{align*}
\mathcal H_V(x,y)^{\theta_1}\left(\frac{W(x)}{W(y)}\right)^{\frac1p}\lesssim\mathcal H_V(x,y)^{\theta_1-\theta}(1+d(x,y))^k\lesssim1
\end{align*}
by \eqref{eq:shen}. Thus \eqref{eq:G} holds, which completes the proof.
\end{proof}

Taking $\varphi=0$ in the above proposition, we obtain the first inclusion in \eqref{eq:inclusions}. The remaining inclusions follow from Theorem~\ref{thm:main}. We next give two families of weights to show that the first inclusions in \eqref{eq:inclusions} and \eqref{eq:inclusionsR} are strict.

\subsection{Powers and exponentials}
Let $\lambda\in\R$. We first show that the weight
\begin{align*}
w(x)=(1+|x|)^\lambda
\end{align*}
satisfies \eqref{eq:A} and \eqref{eq:G}. Indeed, fixing one point at the origin in \eqref{eq:rho}, we obtain $\rho(y)\lesssim(1+|y|)^\gamma$. Consequently,
\begin{align*}
\frac{1+|x|}{1+|y|}\le1+\frac{|x-y|}{1+|y|}\lesssim1+\frac{|x-y|}{\rho(y)}\lesssim(1+d(x,y))^k.
\end{align*}
Interchanging $x,y$ in the above inequality and applying \eqref{eq:shen}, we obtain \eqref{eq:factorG} for $\varphi=p^{-1}\log w$ with any $0<\theta<1$.

On the other hand, for the classical weight class we have
\begin{align}\label{eq:classicalpower}
(1+|x|)^\lambda\in A_p\quad\Longleftrightarrow\quad-n<\lambda<n(p-1).
\end{align}
For $r\ge2$, integration in polar coordinates gives
\begin{align*}
\avg{(1+|\cdot|)^\lambda}{B(0,r)}\asymp\begin{cases}r^\lambda&\lambda>-n,\\
r^{-n}\log r&\lambda=-n,\\
r^{-n}&\lambda<-n.\end{cases}
\end{align*}
Taking $\lambda$ and $-\lambda/(p-1)$ in the above estimate gives the necessary condition and excludes both endpoints. To prove sufficiency, use $B(x,r)\subset B(0,3r)$ when $|x|\le2r$. In the other case the weight is comparable to a constant on $B(x,r)$. For $r\le2$, the ratio of the supremum to the infimum of the weight on the ball is at most $5^{|\lambda|}$.

Now choose $c_0>0$ such that $\mathcal H_V(x,y)\lesssim\e^{-c_0d(x,y)}$. Then the weight
\begin{align*}
w(x)=\e^{sd(0,x)},\qquad0<|s|<pc_0,
\end{align*}
also satisfies \eqref{eq:A} and \eqref{eq:G}. Indeed, by the triangle inequality, $|d(0,x)-d(0,y)|\le d(x,y)$. Hence \eqref{eq:factorG} holds with $v=1$ and $\theta=|s|/(pc_0)$. We claim that this weight does not belong to $A_q$ for any $1<q<\infty$. By \eqref{eq:d}, we have $d(0,x)\gtrsim r^{1-\gamma}$ on $r/2<|x|<r$ for sufficiently large $r$. Integrating one factor over this annulus and the other over $B(0,1)$, we obtain, with $q'=q/(q-1)$,
\begin{align*}
\avg w{B(0,r)}\avg{w^{1-q'}}{B(0,r)}^{q-1}\gtrsim r^{-nq}\e^{c|s|r^{1-\gamma}}\longrightarrow\infty.
\end{align*}

In the case $V=\mu^2$, $\mu>0$, take $w(x)=\e^{sx_1}$. By Corollary~\ref{cor:constant} below, we have
\begin{align*}
\eqref{eq:R}\quad\Longleftrightarrow\quad\eqref{eq:H}\quad\Longleftrightarrow\quad|s|<p\mu.
\end{align*}
When $s\ne0$, this weight does not belong to $A_p$. Indeed, integrating the two factors over the balls $B(\pm(r/2)e_1,r/4)\subset B(0,r)$ in the appropriate order, we obtain
\begin{align*}
\avg w{B(0,r)}\avg\sigma{B(0,r)}^{p-1}\gtrsim\e^{\frac{|s|r}2}.
\end{align*}

\subsection{The local condition for the Riesz transform}
We have seen that when $n=1$, \eqref{eq:A} implies \eqref{eq:T} under \eqref{eq:RH}. For $n\ge2$, we now construct a weight $u\in A_1$ such that multiplying the above power and exponential weights by $u^{1-p}$ gives weights satisfying \eqref{eq:T} as well. Recall that $u\in A_1$ means that $Mu\lesssim u$ almost everywhere.

\begin{proposition}\label{prop:allV}
Assume \eqref{eq:RH} and $n\ge2$. Choose $n/2<q_1<n$ such that $V\in RH_{q_1}$ as in Section~\ref{sec:pre}, and set
\begin{align}\label{eq:adapt}
u=\left(M\big(1+(\rho^2V)^{q_1}\big)\right)^{\frac1{q_1}-\frac1n}.
\end{align}
Then $u\in A_1$. For any $1<p<\infty$ and $\lambda\in\R$, the weight
\begin{align*}
w(x)=u(x)^{1-p}(1+|x|)^\lambda
\end{align*}
satisfies both \eqref{eq:R} and \eqref{eq:H}, and we have
\begin{align*}
w\in A_p\quad\Longleftrightarrow\quad-n<\lambda<n(p-1).
\end{align*}
The weights $u(x)^{1-p}\e^{sd(0,x)}$, $0<|s|<pc_0$, also satisfy both estimates but do not belong to $A_r$ for any $1<r<\infty$.
\end{proposition}

\begin{proof}
Set $F=1+(\rho^2V)^{q_1}$. By \eqref{eq:rho} and \eqref{eq:mass}, we have $\int_{B_i}F\lesssim|B_i|$. Covering $B(x,r)$ as in the proof of Proposition~\ref{prop:factor}, we obtain
\begin{align*}
\avg F{B(x,r)}\lesssim1,\qquad r\ge\rho(x).
\end{align*}
By local integrability, the differentiation theorem and the above estimate, $MF$ is finite almost everywhere. For $D=B(x,r)$ and $0<\delta<1$, we have
\begin{align*}
\avg{(MF)^\delta}D\lesssim_\delta\left(\sup_{R\ge r}\avg F{B(x,R)}\right)^\delta\lesssim_\delta\operatorname*{ess\,inf}_D(MF)^\delta.
\end{align*}
Indeed, to estimate the contribution from $2D$, integrate the weak $(1,1)$ estimate
\begin{align*}
\frac{|\{y\in D:M(F\mathbf1_{2D})(y)>t\}|}{|D|}\lesssim\min\{1,t^{-1}\avg F{2D}\}
\end{align*}
against $\delta t^{\delta-1}\,\dd t$. For the remaining part, any ball centered in $D$ which meets the complement of the doubled ball has radius at least $r$ and is contained in a ball centered at $x$ of twice its radius. The last inequality follows from $B(x,R)\subset B(y,2R)$ for $y\in D$. Taking $\delta=n/q_1-1$ and noting that $0<\delta<1$, we obtain
\begin{align}\label{eq:uavg}
u\ge1,\qquad u\in A_1,\qquad\avg{u^n}{B(x,r)}\lesssim1\quad(r\ge\rho(x)).
\end{align}

We next claim that for $B=B(z,\tau a)$, $a=\rho(z)$,
\begin{align}\label{eq:ub}
a|b_B(x)|\lesssim u(x)\qquad\text{for almost every }x\in B.
\end{align}
To prove this, let $\Phi_a$ denote the fundamental solution of $-\Delta$ given by
\begin{align*}
\Phi_a(x)=\begin{cases}\frac1{2\uppi}\log\frac a{|x|},&n=2,\\
\frac{|x|^{2-n}}{(n-2)|\mathbb S^{n-1}|},&n\ge3.\end{cases}
\end{align*}
Note that $P=\Phi_a*(\mathbf1_{2B}Vh_B)$ is bounded on $2B$ by \eqref{eq:kato} with $s=a$, since $2B\subset B(x,a)$ for $x\in2B$. Moreover, $h_B+P$ is harmonic there. Applying the interior gradient estimate and using $|\nabla\Phi_a(x)|\lesssim|x|^{1-n}$ and $h_B\ge1/2$, we obtain
\begin{align*}
a|b_B(x)|\lesssim1+a\int_{2B}|x-y|^{1-n}V(y)\,\dd y.
\end{align*}
Set $l=a(MF(x))^{-1/n}$. Note that on $2B$ we have $\rho\asymp a$. Summing over dyadic annuli for $|x-y|\le l$ and applying H\"older's inequality for $|x-y|>l$, we obtain
\begin{align*}
a\int_{2B\cap B(x,l)}|x-y|^{1-n}V(y)\,\dd y&\lesssim\frac la(MF(x))^{\frac1{q_1}}=u(x),\\
a\int_{2B\setminus B(x,l)}|x-y|^{1-n}V(y)\,\dd y&\lesssim a\,l^{1-\frac n{q_1}}\|V\|_{L^{q_1}(2B)}\\
&\lesssim\left(\frac la\right)^{1-\frac n{q_1}}=u(x).
\end{align*}
Here we have used $q_1<n$ and \eqref{eq:mass}. This proves our claim \eqref{eq:ub}.

Let $v=u^{1-p}$. Then $v\in A_p$ since $u\in A_1$. To verify \eqref{eq:T}, take $t=np/(n+p-1)$. We have $1<t<n$ and $t^*=nt/(n-t)=np/(n-1)$. By \eqref{eq:ub}, H\"older's inequality and the Sobolev inequality, for every $\psi\in C_c^\infty(B)$ we obtain
\begin{align*}
\|b_B\psi\|_{L^p(B,v)}&\lesssim a^{-1}\|u\|_{L^n(B)}^{\frac1p}\|\psi\|_{L^{t^*}(B)}\\
&\lesssim a^{-1}\|u\|_{L^n(B)}^{\frac1p}\|\nabla\psi\|_{L^t(B)}\\
&\le Ca^{-1}\|u\|_{L^n(B)}\|\nabla\psi\|_{L^p(B,v)}\lesssim\|\nabla\psi\|_{L^p(B,v)}.
\end{align*}
Indeed, since $1/t=1/p+1/(np')$, we have
\begin{align*}
\|\nabla\psi\|_{L^t(B)}\le\|\nabla\psi\|_{L^p(B,v)}\|u\|_{L^n(B)}^{\frac1{p'}}.
\end{align*}
Also, $\|u\|_{L^n(B)}\lesssim a$ by applying \eqref{eq:uavg} to $B(z,a)$.

Note that $(1+|x|)^\lambda$ and $\e^{sd(0,x)}$ are each comparable to a constant on $B$, uniformly in the choice of the ball. Hence \eqref{eq:T} still holds if we multiply $v$ by either weight. As before, Proposition~\ref{prop:factor} gives \eqref{eq:A} and \eqref{eq:G}. The two estimates now follow from Theorem~\ref{thm:rough}.

Finally, let $E=\{x:R/2<|x|<R\}$, where $R$ is sufficiently large. By \eqref{eq:uavg} and Jensen's inequality, we have
\begin{align*}
1\le\avg uE\lesssim1,\qquad1\ge\avg vE\ge\avg uE^{1-p}\gtrsim1.
\end{align*}
Summing over dyadic annuli, we see that on large balls centered at the origin the averages of $w$ and $w^{1-p'}$ are comparable to those of $(1+|x|)^\lambda$ and its dual weight, respectively. For $B(x,r)$ with $|x|>2r$ or with $r$ bounded, we use $v\in A_p$. Thus the stated range follows from \eqref{eq:classicalpower}. Using the same annuli, we obtain the assertion for the exponential weights by noting that $v^{1-r'}\ge1$ when $s<0$.
\end{proof}

\subsection{A singular potential in every dimension \texorpdfstring{$n\ge2$}{n at least 2}}
We now give a potential for which the Riesz transform weight class and $A_p$ are incomparable for every $1<p<\infty$. Let $n\ge2$, set $r=|x|$ and define
\begin{align*}
V(x)=1+\frac{2(3n-4)}9\frac{r^{-\frac43}}{1+r^{\frac23}},\qquad w(x)=r^{\frac13-n}.
\end{align*}
Here $V\asymp1+r^{-4/3}$. To see that the potential belongs to $RH_{2n/3}$ and that $w\in A_1$, we use the estimate
\begin{align*}
\avg{|\cdot|^{-\alpha}}{B(x,s)}\asymp(|x|+s)^{-\alpha},\qquad0<\alpha<n.
\end{align*}
To prove this estimate, consider separately the cases $|x|>2s$ and $|x|\le2s$. In the latter case, integrate over $B(0,3s)$ to obtain the upper bound. Since $V\ge1$ and $s^{2-n}\int_{B(x,s)}V\lesssim s^2+s^{2/3}$, we have $\rho\asymp1$. Consequently, $W(x)\asymp(1+|x|)^{1/3-n}$ and \eqref{eq:G} follows from \eqref{eq:shen}. Also, \eqref{eq:H} holds for every $1<p<\infty$ since $H^*f\lesssim Mf$.

We next show that \eqref{eq:R} fails for every $1<p<\infty$. Set $U=1+r^{2/3}$. Since the flux of $\nabla U$ across the sphere of radius $s$ is $O(s^{n-4/3})$ as $s\downarrow0$, we obtain $\Delta U=2(3n-4)r^{-4/3}/9$ in the sense of distributions. Hence $LU=U$. Choose $\chi\in C_c^\infty(\R^n)$ equal to one on $B(0,1)$ and set $u=\chi U$. Near the origin, $|\nabla u|^2\lesssim r^{-2/3}$ and $V|u|^2\lesssim r^{-4/3}$. Both terms are locally integrable even when $n=2$. Thus $u$ belongs to the form domain and the distribution
\begin{align*}
f=Lu=\chi U-2\nabla\chi\cdot\nabla U-U\Delta\chi
\end{align*}
is bounded and compactly supported. By density, the identity for the form extends from $C_c^\infty$ to the form domain. Hence $u\in D(L)$. Since $V\ge1$, we have $p_t(x,y)\le\e^{-t}h_t^0(x-y)$ and therefore
\begin{align*}
|g|=|L^{-\frac12}f|\lesssim\int_0^\infty\e^{-t}Mf\,\frac{\dd t}{\sqrt t}\lesssim Mf.
\end{align*}
It follows that $g\in L^2\cap L^p(w)$. On the other hand, $Rg=\nabla L^{-1}f=\nabla u$ and
\begin{align*}
\int_{|x|<1}|Rg(x)|^pw(x)\,\dd x\asymp\int_0^1r^{-\frac{p+2}3}\,\dd r=\infty.
\end{align*}
Truncating $g$ in both spaces and using the unweighted $L^2$ boundedness of $R$, we obtain the desired conclusion. In particular, we cannot omit \eqref{eq:T} in Theorem~\ref{thm:rough}.

For the same potential, we now take
\begin{align*}
\widetilde w(x)=(1+|x|^{-\frac{8n}9})^{\frac{1-p}{2n}}(1+|x|)^{-n}.
\end{align*}
Since $\rho\asymp1$ and $1+V^{2n/3}\asymp1+|x|^{-8n/9}\in A_1$, we take $q_1=2n/3$ in \eqref{eq:adapt} to obtain
\begin{align*}
\left(M\big(1+(\rho^2V)^{\frac{2n}3}\big)\right)^{\frac1{2n}}\asymp(1+|x|^{-\frac{8n}9})^{\frac1{2n}}.
\end{align*}
Applying Proposition~\ref{prop:allV} with $\lambda=-n$, we obtain
\begin{align*}
\widetilde w\notin A_p,\qquad\|Rf\|_{L^p(\widetilde w)}+\|H^*f\|_{L^p(\widetilde w)}\lesssim\|f\|_{L^p(\widetilde w)}.
\end{align*}

\subsection{A potential of compact support}
We drop the reverse H\"older assumption here and in Section~\ref{sec:general}. Take $V=\varepsilon\mathbf1_{B(0,1)}$ with $\varepsilon>0$. Then
\begin{align*}
\frac{\avg{V^q}{B(0,r)}^{\frac1q}}{\avg V{B(0,r)}}=r^{n(1-\frac1q)},\qquad r>1.
\end{align*}
Hence $V\notin RH_q$ for every $q>1$.

\begin{proposition}\label{prop:compact}
Let $n\ge3$ and $V=\varepsilon\mathbf1_{B(0,1)}$. There exists a constant $\varepsilon_n>0$ such that whenever $0<\varepsilon<\varepsilon_n$ and $1<p<\infty$, we have
\begin{align*}
\{w:\eqref{eq:R}\text{ holds}\}\subsetneq A_p=\{w:\eqref{eq:H}\text{ holds}\}.
\end{align*}
More precisely, if $w(x)=(1+|x|)^\lambda$, then
\begin{align}\label{eq:compactrange}
\eqref{eq:R}\quad\Longleftrightarrow\quad p-n<\lambda<n(p-1).
\end{align}
\end{proposition}

\begin{proof}
Let $D=B(0,1)$. In \eqref{eq:duhamel} we use the estimate $p_s\le h_s^0$ and the identity
\begin{align*}
\frac{h_{t-s}^0(x-z)h_s^0(z-y)}{h_t^0(x-y)}=h_{\frac{s(t-s)}t}^0\left(z-\frac{sx+(t-s)y}t\right).
\end{align*}
For the integral of the right-hand side over $D$, we have the bound $C\min\{1,s^{-n/2}\}$ when $0<s\le t/2$ and the corresponding bound with $t-s$ when $t/2\le s<t$. Since $n>2$, we obtain
\begin{align*}
(1-C_n\varepsilon)h_t^0(x-y)\le p_t(x,y)\le h_t^0(x-y).
\end{align*}
Choose $C_n\varepsilon\le1/2$. It follows that $H^*f\asymp Mf$.

Off the diagonal, write the kernel of $R$ as $K(x,y)=K_0(x-y)+E(x,y)$, where $K_0(x-y)=c_n(y-x)/|x-y|^{n+1}$ is the classical Riesz kernel. It follows from \eqref{eq:duhamel} that
\begin{align}\label{eq:compactE}
E(x,y)=\frac\varepsilon{2\sqrt\uppi}\int_D\int_0^\infty\int_0^\infty\frac{x-z}sh_s^0(x-z)p_t(z,y)\frac{\dd s\,\dd t}{\sqrt{s+t}}\,\dd z.
\end{align}
Using first $(s+t)^{-1/2}\le t^{-1/2}$ and then $(s+t)^{-1/2}\le s^{-1/2}$ in the above integral, we obtain
\begin{align}
|E(x,y)|&\lesssim\varepsilon\int_D\frac{\dd z}{|x-z|^{n-1}|z-y|^{n-1}}\lesssim\varepsilon|x-y|^{2-n},\label{eq:compactnear}\\
|E(x,y)|&\lesssim\varepsilon|x|^{-n}\int_D|z-y|^{2-n}\,\dd z\lesssim\varepsilon|x|^{-n},\qquad|x|\ge2.\label{eq:compactfar}
\end{align}
To obtain the first estimate, extend the integral to $\R^n$ and dilate by $|x-y|$. The above estimates also justify \eqref{eq:compactE}. Indeed, truncate the time integral for $R-R_0$ to $[\delta,T]$, differentiate \eqref{eq:duhamel} with respect to $x$ and apply the dominated convergence theorem for bounded compactly supported $f$. By the spectral theorem, the truncated integrals converge in $L^2$. Hence $(R-R_0)f(x)=\int E(x,y)f(y)\,\dd y$.

Assume that \eqref{eq:R} holds. Let $B=B(x_0,r)$ and $B'=B+4re_1$. When $r\le1$ or $|x_0|\ge10r$, the first component of $K_0$ has a constant sign on each of $B'\times B$ and $B\times B'$, and its absolute value is at least $c_nr^{-n}$. Applying \eqref{eq:compactnear} for $r\le1$ and \eqref{eq:compactfar} otherwise, we obtain the same conclusion for $K$ with the constant $c_n/2$ provided $\varepsilon$ is sufficiently small. We now test with $f_k=\min\{\sigma,k\}\mathbf1_B$ to get
\begin{align*}
r^{-np}w(B')\left(\int_Bf_k\right)^p\lesssim\int_Bf_k^pw\le\int_Bf_k.
\end{align*}
Letting $k\to\infty$ and then interchanging the two balls, we obtain
\begin{align*}
w(B')\sigma(B)^{p-1}+w(B)\sigma(B')^{p-1}\lesssim|B|^p.
\end{align*}
Multiplying the two estimates and using $w(B')\sigma(B')^{p-1}\ge|B|^p$, we obtain the $A_p$ bound on $B$.

For the remaining balls, note that $B(x_0,r)\subset B(0,11r)$. Thus it suffices to consider $B=B(0,r)$ with $r\ge2$. Fix a unit vector $\omega$ and set
\begin{align*}
B'=B(4r\omega,r),\qquad S_\omega=\{x\in B:|x|>1,\ \frac x{|x|}\cdot\omega\ge\frac34\}.
\end{align*}
For $x\in B'$ and $y\in B$, it follows from \eqref{eq:compactfar} that $-\omega\cdot K(x,y)\gtrsim r^{-n}$. Now let $x\in S_\omega$ and $y\in B'$, and put $e=x/|x|$. Then
\begin{align*}
e\cdot(y-x)\ge r,\qquad e\cdot(x-z)>0\quad(z\in D).
\end{align*}
It follows from \eqref{eq:compactE} that $e\cdot K(x,y)\ge e\cdot K_0(x-y)\gtrsim r^{-n}$. Testing in both directions as above gives
\begin{align*}
w(B')\sigma(B)^{p-1}+w(S_\omega)\sigma(B')^{p-1}\lesssim|B|^p.
\end{align*}
As above, we obtain $w(S_\omega)\sigma(B)^{p-1}\lesssim|B|^p$. Finitely many such sets cover $B\setminus\overline D$. Since $r\ge2$, we have
\begin{align*}
w(B)\le\left(1+\frac{w(D)}{w(2D\setminus\overline D)}\right)w(B\setminus\overline D).
\end{align*}
Hence $w\in A_p$.

Now take $w(x)=(1+|x|)^\lambda$. When $2<|x|<3$ and $|y|$ is sufficiently large, restrict the integration in \eqref{eq:compactE} to $1<s<2$ and $|y|^2<t<2|y|^2$. By the positivity of the radial component and the estimate $p_t\ge h_t^0/2$, we have
\begin{align*}
\frac x{|x|}\cdot K(x,y)\ge c_n\varepsilon|y|^{1-n}-C_n|y|^{-n}\gtrsim\varepsilon|y|^{1-n},\qquad|y|\ge R_\varepsilon.
\end{align*}
Taking nonnegative test functions supported in $|y|\ge R_\varepsilon$ and applying duality, we obtain
\begin{align*}
\int_{|y|\ge R_\varepsilon}|y|^{(1-n)p'}\sigma(y)\,\dd y\asymp\int_{R_\varepsilon}^\infty r^{\frac{1-n-\lambda}{p-1}}\,\dd r<\infty.
\end{align*}
Hence $\lambda>p-n$. Together with \eqref{eq:classicalpower}, this proves the necessity of the condition in \eqref{eq:compactrange}.

Conversely, assume that $p-n<\lambda<n(p-1)$. By \eqref{eq:classicalpower}, it suffices to estimate the integral with kernel $E$. The part over $|x-y|<1$ is bounded by $CMf(x)$ in view of \eqref{eq:compactnear}. If $|x-y|\ge1$ and $|y|\le2(1+|x|)$, then $|E(x,y)|\lesssim(1+|x|)^{-n}$ by \eqref{eq:compactnear} and \eqref{eq:compactfar}, which gives the same bound for this part. For $|y|>2(1+|x|)$, we estimate the integral over $D$ in \eqref{eq:compactnear} to obtain
\begin{align*}
|E(x,y)|\lesssim(1+|x|)^{1-n}|y|^{1-n}.
\end{align*}
Set $a=1+|x|$. Since $\lambda>p-n$, we have
\begin{align*}
\left(\int_{|y|>2a}|y|^{(1-n)p'}\sigma(y)\,\dd y\right)^{\frac1{p'}}\asymp a^{1-\frac{n+\lambda}p}.
\end{align*}
By H\"older's inequality, we have
\begin{align*}
\int_{|y|>2a}|E(x,y)f(y)|\,\dd y\lesssim a^{2-n-\frac{n+\lambda}p}\|f\|_{L^p(w)}.
\end{align*}
Since $n>2$, the function $a^{p(2-n)-(n+\lambda)}w(x)=a^{p(2-n)-n}$ is integrable. This completes the proof of \eqref{eq:compactrange}. For example, the weight $(1+|x|)^{p-n}$ belongs to $A_p$ but does not satisfy \eqref{eq:R}.
\end{proof}

\section{Bailey's conjecture and constant potentials}\label{sec:examples}

\subsection{Balls in the Agmon distance}
Let $D=B_d(x,l)=\{y:d(x,y)<l\}$. Following Bailey \cite[Definition~1.1]{Bailey}, we define the weight class by
\begin{align*}
w\in S^V_{p,c}\quad\Longleftrightarrow\quad\sup_{x\in\R^n,\;l>0}\e^{-cl}\avg wD^{\frac1p}\avg\sigma D^{\frac1{p'}}<\infty.
\end{align*}
Bailey proved a sufficient condition for the boundedness of $R$ in \cite[Theorem~1.1]{Bailey}. For positive constant potentials, he also proved both inclusions for $R$ in \cite[Theorem~7.2]{Bailey}. We now establish the two chains of inclusions in \cite[Conjecture~1.1]{Bailey}.

\begin{corollary}\label{cor:Bailey}
Suppose that \eqref{eq:RH} holds. Then there exist constants $0<c_1<c_2$, independent of $p$, such that for every $1<p<\infty$,
\begin{align*}
S^V_{p,c_1}\subseteq\{w:\eqref{eq:H}\text{ holds}\}\subseteq S^V_{p,c_2}.
\end{align*}
If $q\ge n$ in \eqref{eq:RH}, we have the same inclusions with \eqref{eq:R} in place of \eqref{eq:H}.
\end{corollary}

\begin{proof}
For $0<l\le1$, it follows from \eqref{eq:d} that
\begin{align*}
B(x,cl\rho(x))\subset B_d(x,l)\subset B(x,Cl\rho(x)).
\end{align*}
Consequently, the condition restricted to these balls is equivalent to \eqref{eq:A}. Now assume that $w\in S^V_{p,c_1}$. Take $D=B_d(x,d(x,y)+C_0)$, where $C_0$ is chosen sufficiently large so that $B_x\cup B_y\subset D$. By \eqref{eq:d}, both $|D|/|B_x|$ and $|D|/|B_y|$ are bounded by a constant times a fixed power of $1+d(x,y)$. Hence
\begin{align*}
\left(\frac{W(x)}{W(y)}\right)^{\frac1p}&\le\avg w{B_x}^{\frac1p}\avg\sigma{B_y}^{\frac1{p'}}\\
&\lesssim(1+d(x,y))^{D_0}\e^{c_1d(x,y)}.
\end{align*}
Choose $c_1<c/2$, where $c$ is the decay constant in the upper estimate of \eqref{eq:shen}. Then \eqref{eq:G} holds with $\theta=1/2$. Theorem~\ref{thm:main} now gives both inclusions on the left.

To prove the inclusions on the right, we need only assume \eqref{eq:H} since it follows from \eqref{eq:R}. By \eqref{eq:poly} and the lower bound in \eqref{eq:shen}, there exists a constant $C_1$ independent of $p,w$ such that
\begin{align*}
\left(\frac{W(u)}{W(v)}\right)^{\frac1p}\lesssim_{p,w}\e^{C_1d(u,v)}.
\end{align*}
Now let $l\ge1$ and cover $D=B_d(x,l)$ by the balls $B_i$ which intersect it. Their centers have Agmon distance at most $l+C$ from $x$. By \eqref{eq:d}, \eqref{eq:pack} and $|D|\gtrsim|B_x|$, we obtain $\sum_i|B_i|\lesssim(1+l)^{D_1}|D|$ for some $D_1>0$. Hence
\begin{align*}
\avg wD^{\frac1p}\avg\sigma D^{\frac1{p'}}&\lesssim(1+l)^{D_1}\max_{i,j}\left(\frac{W(z_i)}{W(z_j)}\right)^{\frac1p}\\
&\lesssim_{p,w}(1+l)^{D_1}\e^{2C_1l}
\end{align*}
by \eqref{eq:localcomp}. Taking $c_2>2C_1$ sufficiently large proves both inclusions on the right.
\end{proof}

\subsection{A positive constant potential}

\begin{corollary}\label{cor:constant}
Let $V=\mu^2$, where $\mu>0$. Then \eqref{eq:R} and \eqref{eq:H} are equivalent, and each holds if and only if there exists $0<c<2p$ such that
\begin{align}\label{eq:constant}
\avg w{B(x,r)}\avg\sigma{B(x,r)}^{p-1}\lesssim\e^{c\mu r},\qquad x\in\R^n,\quad r>0.
\end{align}
In particular, for $w(x)=\e^{s_0x_1}$ the exact range is $|s_0|<p\mu$.
\end{corollary}

\begin{proof}
In this case $a=\rho(x)=(\mu^2|B(0,1)|)^{-1/2}$. Since $p_t(x,y)=\e^{-\mu^2t}h_t^0(x-y)$, we obtain
\begin{align}\label{eq:constantG}
\mathcal H_V(x,y)=\sup_{t>0}\e^{-\mu^2t-\frac{|x-y|^2}{4t}}=\e^{-\mu|x-y|}.
\end{align}
Note that for $x\ne y$, the supremum is attained at $t=|x-y|/(2\mu)$.

By \eqref{eq:constantG} and Theorem~\ref{thm:main}, each of the two estimates holds if and only if \eqref{eq:A} holds and there exists $0<b<1$ such that
\begin{align}\label{eq:logW}
|\log W(x)-\log W(y)|\le pb\mu|x-y|+C.
\end{align}
When $r>a$, the balls of the covering intersecting $B(x,r)$ have total volume at most $C|B(x,r)|$, and the distance between any two of their centers is at most $2r+2a$. Applying \eqref{eq:localcomp} and \eqref{eq:logW}, we see that the product in \eqref{eq:constant} is bounded by $C\e^{2pb\mu r}$. For $r\le a$, apply \eqref{eq:A} directly.

Conversely, it follows from \eqref{eq:constant} that \eqref{eq:A} holds. Note that the ball of radius $|x-y|/2+a$ centered at $(x+y)/2$ contains both $B_x$ and $B_y$. Applying \eqref{eq:constant} to this ball, we obtain
\begin{align*}
\frac{W(x)}{W(y)}\le\avg w{B_x}\avg\sigma{B_y}^{p-1}\lesssim(1+\mu|x-y|)^{np}\e^{\frac{c\mu|x-y|}2}.
\end{align*}
Thus \eqref{eq:logW} holds for $c/(2p)<b<1$. Finally, if $w(x)=\e^{s_0x_1}$, then $W(x)/W(y)=\e^{s_0(x_1-y_1)}$, which gives the stated range. In every dimension, it follows from \eqref{eq:constantG} that the endpoint weights with $|s_0|=p\mu$ satisfy the bound in \eqref{eq:G} with $\theta=1$.
\end{proof}

\section{General nonnegative potentials}\label{sec:general}

Let $n\ge3$, $1<q<n/2$ and $2<\beta<n/q$. Then the potential $V(x)=|x|^{-\beta}$ belongs to $RH_q$. However,
\begin{align*}
r^{2-n}\int_{B(0,r)}V=C_{n,\beta}r^{2-\beta}\longrightarrow\infty\qquad(r\downarrow0).
\end{align*}
In fact, $\int_{|y|<s}|y|^{2-n}V(y)\,\dd y=\infty$ for every $s>0$, so the local estimate in \eqref{eq:kato} fails at the origin. In dimension two, if a smooth nonnegative potential has integral less than one, then $\rho(x)=\infty$ everywhere. We conclude by giving a test for each operator in all dimensions without assuming the reverse H\"older inequality.

Let $n\ge1$ and $0\le V\in L^1_{\mathrm{loc}}(\R^n)$. For any two dyadic cubes $P,Q$, define
\begin{align*}
U_{P,T}&=\frac1{\sqrt\uppi}\int_0^TH_t\mathbf1_P\,\frac{\dd t}{\sqrt t},\\
A(Q,P)&=\lim_{T\to\infty}\frac1{|Q|}\int_{\partial Q}U_{P,T}\nu_Q\,\dd S.
\end{align*}
Here $\nu_Q$ denotes the outward unit normal, and the boundary integral is defined by the Sobolev trace. In dimension one it is the difference of the values at the endpoints. We first integrate over the boundary and then take the limit, since $U_{P,T}$ itself need not have a finite limit when $n=1$. As in \eqref{eq:matrix}, set
\begin{align*}
k_t(Q,P)=\avg{H_t\mathbf1_P}Q.
\end{align*}
Enumerate the positive rational numbers as $t_1,t_2,\ldots$. Let $\mathcal P$ be a finite family of pairwise disjoint dyadic cubes. For rational coefficients $\lambda_P$ and an integer $N\ge1$, define
\begin{align*}
a_N(Q)&=\min\left\{N,\left|\sum_{P\in\mathcal P}\lambda_PA(Q,P)\right|\right\},\\
b_N(Q)&=\max_{1\le j\le N}\sum_{P\in\mathcal P}|\lambda_P|k_{t_j}(Q,P).
\end{align*}
Let $D$ be a bounded finite union of dyadic cubes and denote by $\mathcal D_k(D)$ its partition into cubes of side length $2^{-k}$ for sufficiently large $k$.

\begin{proposition}\label{prop:arbitrary}
The estimate \eqref{eq:R} holds if and only if
\begin{align}\label{eq:discrete}
\lim_{k\to\infty}\sum_{Q\in\mathcal D_k(D)}w(Q)a_N(Q)^p\le C\sum_{P\in\mathcal P}|\lambda_P|^pw(P)
\end{align}
where $C$ is independent of $\mathcal P$, the coefficients, $N$ and $D$. The estimate \eqref{eq:H} holds if and only if the same inequality holds with $b_N(Q)$ in place of $a_N(Q)$.
\end{proposition}

\begin{proof}
First note that $U_{P,T}\in D(L^{1/2})\subset W^{1,2}(\R^n)$ and
\begin{align*}
L^{\frac12}U_{P,T}=\phi_T(L)\mathbf1_P,\qquad\phi_T(\lambda)=\frac1{\sqrt\uppi}\int_0^{T\lambda}\e^{-s}\frac{\dd s}{\sqrt s}.
\end{align*}
Note that $0\le\phi_T\le1$ and $\phi_T(\lambda)\to1$ for every $\lambda>0$. Since the $L^2$ null space is trivial, the spectral theorem gives $\nabla U_{P,T}=R\phi_T(L)\mathbf1_P\to R\mathbf1_P$ in $L^2$. By the divergence theorem, the limit defining $A(Q,P)$ exists and equals $\avg{R\mathbf1_P}Q$. Taking $f=\sum_{P\in\mathcal P}\lambda_P\mathbf1_P$, we see that the limits in the two tests are, respectively,
\begin{align*}
\int_D\min\{N,|Rf|\}^pw,\qquad\int_D\left(\max_{1\le j\le N}H_{t_j}|f|\right)^pw
\end{align*}
by dyadic differentiation and bounded convergence. This proves necessity.

To prove sufficiency, note that for $f\in L^2$ we can choose a version of the heat integrals continuous in $t>0$ for almost every $x$. Indeed, fix a rational number $s>0$ and write $H_tf=H_s(H_{t-s}f)$ for $t>s$. By the Gaussian bound, $p_s(x,\cdot)$ belongs to $L^2$ for almost every point, and $t\mapsto H_{t-s}f$ is continuous in $L^2$. Outside a common null set, these versions agree at rational times, and by continuity they agree at every time in their common domain.

Let $N\to\infty$ and exhaust $\R^n$ by $D$. Each test gives the corresponding estimate for dyadic step functions with rational coefficients. By dyadic differentiation and rounding the coefficients, we can approximate any bounded compactly supported real-valued function simultaneously in $L^2$ and $L^p(w)$ by such step functions. Using $L^2$ convergence for $R$ and for each of the countably many heat operators, we pass to a common subsequence converging almost everywhere and apply Fatou's lemma. For complex-valued functions, we consider the real and imaginary parts separately for $R$ and use positivity for $H^*$. This completes the proof.
\end{proof}

Thus Proposition~\ref{prop:arbitrary} expresses both norm inequalities in terms of cube masses and coefficients of the scalar heat equation alone. For the heat maximal operator, Theorem~\ref{thm:matrix} uses the reverse H\"older assumption to reduce the test to the local weight condition and a matrix estimate on the covering balls, with one prescribed radius at each center.

\section*{}

\subsection*{Declaration of AI usage}

During the preparation of the manuscript, the authors used GPT-6.3 Astra to assist with computations and language editing. The authors take responsibility for the mathematical arguments and the final content of the paper.

\subsection*{Acknowledgments}

The authors were supported by National Key R$\&$D Program of China 2022YFA1005700. Y. Wang was supported by the China Postdoctoral Science Foundation (No. 2026M804234). L. Yan was supported by NNSF of China (No. 12571111).

\end{document}